\documentclass[11pt,a4paper]{amsart}

\usepackage[T1]{fontenc}
\usepackage{relsize}
\usepackage{amssymb}
\usepackage{amsfonts}
\usepackage{amsthm}
\usepackage{amsmath}
\usepackage{mathtools}
\usepackage{amscd}
\usepackage[utf8]{inputenc}
\usepackage{t1enc}
\usepackage[mathscr]{eucal}
\usepackage{indentfirst}
\usepackage{graphicx}
\usepackage{graphics}
\usepackage{wasysym}
\usepackage{pict2e}
\usepackage{lmodern}    
\usepackage{ifthen}  
\usepackage{epic}
\numberwithin{equation}{section}
\usepackage[margin= 3.6 cm]{geometry}
\usepackage{epstopdf} 
\usepackage{tikz-cd}
\tikzcdset{scale cd/.style={every label/.append style={scale=#1},
    cells={nodes={scale=#1}}}}
\usetikzlibrary{matrix,arrows,decorations.pathmorphing}
\usepackage{yhmath}
\author{Bence Hevesi \and Vaughan McDonald}

\usepackage{mathrsfs}
\usepackage{lipsum}

\usepackage[
  backend=biber,
  style=alphabetic,
  maxbibnames=99,
  maxcitenames=99,
  minalphanames=3,
  maxalphanames=4
]{biblatex}

\usepackage[hidelinks]{hyperref}
\hypersetup{
    colorlinks=false, 
    linktoc= all,     
}
\usepackage[noabbrev,capitalize]{cleveref}
\usepackage{url}
\usepackage{textcomp}

\theoremstyle{plain}
\newtheorem{Th}{Theorem}[section]
\newtheorem{Lemma}[Th]{Lemma}

\newtheorem{Prop}[Th]{Proposition}

\newtheorem{ass}[Th]{Assumption}

\theoremstyle{definition}

\newtheorem{Def}[Th]{Definition}

\newtheorem{Rem}[Th]{Remark}
\newtheorem{?}[Th]{Problem}

\newcommand{\nc}{\newcommand}
\newcommand{\wt}{\widetilde}
\newcommand{\on}{\operatorname}
\newcommand{\im}{\operatorname{im}}
\nc{\Q}{\mathbf{Q}}
\nc{\T}{\mathbf{T}}
\nc{\mf}{\mathfrak}
\nc{\ol}{\overline}
\nc{\Ext}{\on{Ext}}
\newcommand{\Hom}{{\mathrm{Hom}}}
\newcommand{\GL}{\mathrm{GL}}

\newcommand{\mc}{\mathcal}
\newcommand{\wh}{\widehat}

\newcommand{\Frob}{\textnormal{Frob}}

\begin{document}
\title[Partially completed cohomology and local-global compatibility]{Partially completed cohomology and local-global compatibility over CM fields}
\makeatletter
\@namedef{subjclassname@2020}{
 \textup{2020} Mathematics Subject Classification}
\makeatother
\keywords{Langlands reciprocity, local-global compatibility, Galois representations, automorphic representations} 
\subjclass[2020]{ 11F75, 11F70 (Primary); 11F80, 11F33 (Secondary)}

\begin{abstract}
    We introduce a new technique, using partially completed cohomology, to study local properties of automorphic Galois representations over CM fields. As an application, we reprove a recent result of A'Campo--Hevesi--Thorne--Whitmore, showing that automorphic Galois representations are de Rham at $p$-adic places. Additionally, under some technical assumptions, we prove an integral local-global compatibility result at $p$ without a nilpotent ideal.
\end{abstract}

\maketitle

\tableofcontents

\section{Introduction}
In this paper, we introduce a new technique for studying local-global compatibility questions in the global Langlands programme over CM number fields. More specifically, we introduce a method for studying the cohomology of unitary Shimura varieties and as an application we give a new proof of a theorem of A'Campo--Hevesi--Thorne--Whitmore \cite{Aca25}, which we restate here:

\begin{Th}
\label{main theorem: LGC at p for automorphic Galois repns}Let $p$ be a rational prime number and $n\geq 2$ be an integer.
    Let $F$ be a CM number field, let $\pi$ be a regular algebraic cuspidal automorphic representation of $\textnormal{Res}_{F/\mathbf{Q}}\textnormal{GL}_n$ of weight $\lambda\in (\mathbf{Z}^n_+)^{\Hom(F,\mathbf{C})}$ and let $\iota:\overline{\mathbf{Q}}_p\xrightarrow{\sim}\mathbf{C}$ be a field isomorphism. 
    
    Then the semi-simple Galois representation $r_{\pi,\iota}:\textnormal{Gal}(\overline{F}/F)\to \textnormal{GL}_n(\overline{\mathbf{Q}}_p)$ constructed in \cite{HLTT16} is potentially semi-stable with labelled Hodge--Tate weights
    \begin{equation*}
        \lambda_{\iota\tau ,1}+n-1>\cdots>\lambda_{\iota\tau,n},\textnormal{ }\tau \in \Hom(F,\overline{\mathbf{Q}}_p).
    \end{equation*}
\end{Th}

This was first proved in \cite[Theorem 1.2.1]{Aca25}, which also proves compatibility with the semi-simple local Langlands correspondence at $p$. Our methods, together with the theory of $P$-ordinary parts, are also suitable for reproving this extra compatibility. 

The key novelty of \cite{Aca25} is that it removes all conditions on the residual representation $\ol{r_{\pi, \iota}}$ from previous theorems (see e.g. \cite{ACC23, AC22, CN23, Hev23}). Previously, one needed to assume that $\ol{r_{\pi, \iota}}$ was (1) decomposed generic in the sense of Caraiani--Scholze \cite[]{CS19}, and (2) absolutely irreducible. Correspondingly, this paper had several new key ingredients: (1) a control on the cohomology of unitary Shimura varieties below middle degree (\cite[Theorem 2.5.7]{Aca25}), (2) a construction of pseudodeformation rings with local conditions when the mod $p$ reduction is no longer multiplicity free, and (3) a careful inductive argument analyzing the boundary cohomology of locally symmetric spaces (\cite[\textsection 5]{Aca25}). (1) is used to replace previous torsion vanishing results on cohomology from \cite{CS19}, (2) provides missing foundational results in the deformation theory of pseudorepresentations needed for their $p$-adic approximation argument, and (3) is used to push through previous so-called ``degree shifting'' arguments when the residual representation is no longer irreducible.

In our proof, we still use (1) and (2) crucially, but we substantially simplify the arguments needed in (3). For context, let $F^+\leq F$ be the maximal totally real subfield, let $G = \on{Res}_{F/F^+}\GL_n$, and let $\wt{G}$ be the quasi-split unitary group of signature $(n,n)$. The standard strategy for studying automorphic forms on $G$ is to realize them in the boundary cohomology of the Shimura variety for $\wt{G}$, and to relate boundary cohomology to the middle-degree cohomology $H^d(X^{\wt{G}}_{\wt{K}}, \mc{V}_{\wt{\lambda}})$ of the Shimura variety.
But automorphic forms for $G$ arise in cohomology groups $H^i(X^{G}_K,\mc{V}_{\lambda})$ for degrees $i \le d-1$, so delicate homological algebra has been used to relate such groups to each other.

Our new idea is to study the partially completed cohomology
\begin{equation*}
     \widetilde{H}^{\ast}(\wt{K}^T, \mc{V}_{\wt{\lambda}^T}):=\varprojlim_{k\geq 1}\varinjlim_{K_{G,T}\leq \widetilde{G}_{m+n}(\mathcal{O}_{F^+,T})}H^{\ast}(X_{\widetilde{K}^T\widetilde{K}_T}^{\widetilde{G}_{m+n}},\mc{V}_{\wt{\lambda}^T}/\varpi^k)
\end{equation*}
 of $\wt{G}_{m+n}$, a unitary group of signature $(m+n, m+n)$, for $T$ a subset of the set of $p$-adic places. Our key observation then is that, assuming $\sum_{\ol{v} \notin T}[F_{\ol{v}}^+: \Q_p] < \frac{1}{2}[F^+:\Q]$ and that $m$ is sufficiently large (relative to $n$, $F$ and $T$), this partially completed cohomology (suitably localized) is concentrated in the middle degree $d_{m+n}$ (see Theorem \ref{Th: key theorem on middle degree coh}), at least after inverting a certain Hecke operator $\Delta_q$. Such a statement is true for the generic part of completed cohomology of $\widetilde{G}_n$ by the Calegari--Emerton conjectures \cite{CE12,HansenJohansson2023} and the mod $p$ vanishing results of Caraiani--Scholze \cite{CS19}. On the other hand, such a concentration is wildly untrue for cohomology at finite level, due to the presence of boundary cohomology (in particular, Eisenstein series corresponding to $\GL_n/F$). For partially completed cohomology, we thus need to rule out the presence of higher degree boundary cohomology. Our fix for this is noting that, instead of studying the contribution of Eisenstein series coming from the maximal Levi $\textnormal{Res}_{F/F^+}\textnormal{GL}_n$, one could pass to a larger group $\widetilde{G}_{m+n}=U(m+n,m+n)$ and study the contribution of (generic) Eisenstein series coming from the maximal Levi $\textnormal{Res}_{F/F^+}\textnormal{GL}_n\times U(m,m)$ where we put an auxiliary non-Eisenstein Hecke eigensystem for the $U(m,m)$-factor. In particular, we localize our cohomology at an Eisenstein maximal ideal with this corresponding shape. This way, these Eisenstein series only contribute to degrees well below the middle degree, giving the desired concentration.

This fact has two benefits. First, the suitably localised middle degree cohomology
$\widetilde{H}^{d_{m+n}}(\wt{K}^T, \mc{V}_{\wt{\lambda}^T})_{\widetilde{\mathfrak{m}}}[1/\Delta_q]$ is $\mathcal{O}$-torsion free and has a dense set of locally algebraic vectors coming from cuspidal automorphic representations on $\wt{G}$. Second, its derived $\wt{K}_T$-invariants compute the \textit{entire} cohomology complex at finite level, which by Poincar\'{e} duality directly relates to the below middle degree part of the cohomology complex for the boundary. The first point yields a local-global compatibility at $p$-adic places not in $T$, while the second point automatically yields the desired degree shift.

In case of non-Eisenstein and decomposed generic maximal ideals for $\textnormal{Res}_{F/\mathbf{Q}}\textnormal{GL}_n$, our methods recover various integral local-global compatibility results proven in, say, \cite{CN23, Hev23}. In fact, our methods yield a stronger result: we eliminate the existence of the nilpotent ideal needed in statements such as \cite[Theorem 1.3]{CN23} or \cite[Theorem 1.4]{Hev23}. See Theorem \ref{Th: LGC without nilp ideal}, where for simplicity we have restricted to Iwahori-level and semistable deformation rings. It is hopefully clear that the methods in this paper generalize to other contexts, or problems of this flavour.

\begin{Rem}
    To make our key observation work, we impose assumptions on $T$ that are quite similar to those in \cite[Theorem 1.3]{CN23}. In particular, these assumptions imply that $F^+/\mathbf{Q}$ must be of degree at least $3$, and thus $F^+ \neq \Q$. Such assumptions are negligible for characteristic $0$ applications due to solvable base change, but are genuine conditions for our integral statements. Thus, one can perhaps view our method as a more conceptual explanation for why integral local-global compatibility is more approachable under such a condition.
\end{Rem}

We briefly outline the paper. In Section 2 we outline preliminaries on locally symmetric spaces, Galois representations, and cohomology, including the key cohomological bound from \cite[Theorem 2.5.7]{Aca25}. We derive an upper bound on the amplitude of partially completed boundary cohomology, which allows us to prove the key Theorem \ref{Th: key theorem on middle degree coh}. In Section 3, we use our work to prove the main theorem.

\subsection*{Acknowledgments}
During this work V.M. was supported by NSF Grant MMS-2602410. During this work B.H. was supported by the Engineering and Physical Sciences Research Council grant number EP/Y030648/1. We thank Lambert A'Campo for identifying an error in an earlier version of this paper. 
\subsection*{AI disclosure} We fed a preliminary version of this paper into an LLM, which identified various minor corrections, and one important oversight we made, which we then corrected without LLM input. The ideas, proofs, and writing are all due to the authors.

\subsection{Notation}\label{subsec_notation}

    Given a characteristic $0$ field $F$, we fix an algebraic closure $\overline{F} / F$ and set $G_F$ to be the absolute Galois group $\textnormal{Gal}(\overline{F}/F)$. In the case of number fields, we further fix embeddings $\overline{F} \to \overline{F}_v$ extending the map $F\to F_v$ for each place $v$ of $F$, and, in particular, homomorphisms $G_{F_v} \to G_F$. In case of a finite place $v$ of $F$, we set $\mathcal{O}_{F_v} \subset F_v$ to be its valuation ring, $\varpi_v \in \mathcal{O}_{F_v}$ to be a fixed choice of uniformiser,  and $\Frob_v \in G_{F_v}$ to be a lift of the geometric Frobenius.

    For a rational prime $p$ we write $S_p(F)$ for the set of $p$-adic places of $F$.
    
     For a non-archimedean local field $K$ of characteristic $0$, we write $W_K \leq G_K$ for the Weil group of $K$ and $I_K \leq W_K$ for the inertia subgroup.  Given an algebraically closed field $\Omega$ of characteristic $0$, we denote by $\textnormal{rec}^T_{K}$ the Tate normalised local Langlands correspondence for $\GL_n(K)$. When $\Omega = \mathbf{C}$, it is related to the usual unitary normalisation appearing in \cite{HT01} by $\textnormal{rec}_{K}(\pi |\cdot|^{(1-n)/2}) = \textnormal{rec}_{K}^T(\pi)$.

Given a $p$-adic local field $K$, a continuous embedding $\tau \colon K \hookrightarrow \overline{\mathbf{Q}}_p$, and a Galois representation $\rho \colon G_K \to \GL_n(\overline{\mathbf{Q}}_p)$, we denote by $\mathrm{HT}_\tau(\rho)$ its $\tau$-labelled Hodge--Tate weights: the multiset of integers $i$ such that $\operatorname{gr}^i(\rho \otimes_{\tau, K} \textnormal{B}_{dR})^{G_K} \neq 0$, with multiplicity equal to the dimension of this $\overline{\mathbf{Q}}_p$-vector space. In particular, for the $p$-adic cyclotomic character $\varepsilon_p$, we have $\textnormal{HT}_\tau(\varepsilon_p) = \{-1\}$ for all $\tau$.

Given a ring $R$, we denote by $\textnormal{Mod}(R)$ the category of left $R$-modules and by $ D^+(R)$ and $D^b(R)$ the associated bounded (below) derived categories. Given a commutative ring $T$, and an object $C\in D^+(R)$ equipped with a homomorphism $T\to \textnormal{End}_{D(R)}(C)$, we set $T(C):=\im(T\to \textnormal{End}_{D(R)}(C))$.

Given a locally profinite group $\textnormal{G}$, we denote by $\textnormal{Mod}_{\textnormal{sm}}(\textnormal{G},R)$ the category of left $R[\textnormal{G}]$-modules that are smooth with respect to the action of $\textnormal{G}$. We set $D^+_{\textnormal{sm}}(\textnormal{G},R)$ and $D^b_{\textnormal{sm}}(\textnormal{G},R)$ to be the associated bounded (below) derived categories.

\section{Preliminaries}
\subsection{Locally symmetric spaces}\label{Section: locally symmetric spaces}
Let $F$ be a number field and consider a connected linear algebraic group $G$ over $F$, equipped with an integral model over $\mathcal{O}_F$. 

A compact open subgroup $K_G\leq G(\mathbf{A}_F^{\infty})$ will be called \textit{good} if it is neat and we have $K_G=\prod_{v\textnormal{ finite}}K_{G,v}$ with $K_{G,v}\leq G(\mathcal{O}_{F_v})$ for every finite place $v$ of $F$. For a finite set $S$ of finite places of $F$, a good subgroup $K_G$ will be called $S$-good if $K_{G,v}=G(\mathcal{O}_{F_v})$ as long as $v\notin S$.
\subsubsection{The formalism of locally symmetric spaces} We recall the formalism of locally symmetric spaces used in \cite{CN23} and refer to \textit{loc. cit.} for details.
Given a good subgroup $K_G\leq G(\mathbf{A}^{\infty}_F)$, we let $X_{K_G}^G$ be the corresponding locally symmetric space, $\overline{X}_{K_G}^G$ its Borel-Serre compactification and $\partial X_{K_G}^G=\overline{X}_{K_G}^G\setminus X_{K_G}^G $. The first of these spaces is a smooth manifold with finitely many connected components and the other two are compact manifolds with corners. For a ring $R$, and $X=X_{K_G}^G,\overline{X}_{K_G}^G,\partial X_{K_G}^G$, we denote by $\textnormal{Sh}(X,R)$ the category of sheaves of $R$-modules and note that each of these categories possesses enough injective objects.
We note that, as the open embedding $j:X_{K_G}^G\hookrightarrow \overline{X}_{K_G}^G$ is a homotopy equivalence, for any \textit{locally constant} sheaf $\mathcal{V}\in \textnormal{Sh}(\overline{X}_{K_G}^G,R)$, pulling back along $j$ induces a canonical isomorphism
\begin{equation*}
    R\Gamma(\overline{X}_{K_G}^G,\mathcal{V})\xrightarrow{\sim }R\Gamma(X_{K_G}^G,j^{\ast}\mathcal{V})
\end{equation*}
in $D^+(R)$. We compute compactly supported cohomology of $\mathcal{V}\in \textnormal{Sh} (X_{K_G}^G,R)$ via the formula
\begin{equation*}
    R\Gamma(\overline{X}_{K_G}^G,j_!\mathcal{V})=R\Gamma_c(X_{K_G}^G,\mathcal{V}).
\end{equation*}

We set $\overline{\mathfrak{X}}_G:=\varprojlim_{K_G\textnormal{ good}}\overline{X}_{K_G}^G$, $\partial\mathfrak{X}_G=\varprojlim_{K_G\textnormal{ good}}\partial X_{K_G}^G$ and equip them with the projective limit topology to obtain compact Hausdorff spaces with a continuous right action of $G(\mathbf{A}_F^{\infty})$. For an open subgroup $H\leq G(\mathbf{A}_F^{\infty})$ and a ring $R$, we let $\textnormal{Sh}_{H}(\overline{\mathfrak{X}}_G,R)$, and $ \textnormal{Sh}_{H}(\partial\mathfrak{X}_G,R)$ denote the categories of $H$-equivariant sheaves of $R$-modules on $\overline{\mathfrak{X}}_G$ and $\partial\mathfrak{X}_G$, respectively (cf. \cite[Definition 2.22]{NT16}). By \cite[Lemma 1]{Sch98}, these categories have enough injective objects. Moreover, by \cite[Lemma 2.2.4]{CN23}, the derived global section functors of these spaces (towards $D^+(\textnormal{Sh}_H(\ast,R))$) have bounded cohomological dimension.

By restricting the $G(\mathbf{A}_F^{\infty})$-action to a good subgroup $K_G\leq G(\mathbf{A}_F^{\infty})$, we obtain free $K_G$-spaces in the sense of \cite[Definition 2.23]{NT16}. Thus, for any ring $R$, pulling back sheaves of $R$-modules on $\overline{X}_{K_G}^G$ and $\partial\overline{X}_{K_G}^G$ to $K_G$-equivariant sheaves on $\overline{\mathfrak{X}}_G,$ and $\partial\mathfrak{X}_G$, respectively, induces an equivalence of categories (cf. \cite[Lemma 2.24]{NT16}).

Let $E/\mathbf{Q}_p$ be a finite field extension with ring of integers $\mathcal{O}$ and a choice of uniformiser $\varpi\in \mathcal{O}$. Consider an $S$-good subgroup $K_G$ and an $\mathcal{O}[K_G]$-module $\mathcal{V}$, finite over $\mathcal{O}$. For every integer $k\geq 1$, $\mathcal{V}/\varpi^k$ becomes a smooth representation, yielding a $K_G$-equivariant sheaf of $\mathcal{O}$-modules on the point $\ast$. By pulling back to $\overline{\mathfrak{X}}_G$ and descending, we obtain a sheaf of $\mathcal{O}$-modules $\mathcal{V}/\varpi^k$ on $\overline{X}_{K_G}^G$. By passing to the limit over $k\geq 1$, we obtain a sheaf of $\mathcal{O}$-modules $\mathcal{V}$. We note that, if $\mathcal{V}/\varpi^k$ is free over $\mathcal{O}/\varpi^k$, the obtained sheaf is locally free over $\mathcal{O}/\varpi^k$.

Given a good subgroup $K_G\leq G(\mathbf{A}_F^{\infty})$, and a finite set $S$ of finite places of $F$, the category of $G^S\times K_{G,S}$-equivariant sheaves on a point is equivalent to the category of smooth representations of $G^S\times K_{G,S}$ (cf. \cite[Lemma 2.26]{NT16}). Therefore, for an $\mathcal{O}[K_{G,S}]$-module $\mathcal{V}$, finite over $\mathcal{O}$, we obtain
\begin{equation}\label{Eq: completed cohomology complex}
R\Gamma(\overline{\mathfrak{X}}_G,\mathcal{V}/\varpi^k), R\Gamma(\partial\mathfrak{X}_G,\mathcal{V}/\varpi^k)\in D^b_{\textnormal{sm}}(G^S\times K_{G,S},\mathcal{O}/\varpi^k).
\end{equation} We define compactly supported cohomology as $R\Gamma(\overline{\mathfrak{X}}_G,j_!\mathcal{V})$ for the open embedding $j:\mathfrak{X}_G:=\varprojlim_{K_G\textnormal{ good}}X_{K_G}^G\hookrightarrow\overline{\mathfrak{X}}_G:=\varprojlim_{K_G\textnormal{ good}}\overline{X}_{K_G}^G$.

By \cite[Lemma 2.1.9]{CN23}, the projection formula holds in this context. Namely, given $\mathcal{V}^{\bullet}\in D^b_{\textnormal{sm}}( K_{G,S},\mathcal{O}/\varpi^k)$, we have canonical isomorphisms
\begin{equation}\label{Eq: projection formula}
    R\Gamma(\overline{\mathfrak{X}}_{G},\mathcal{V}^{\bullet})\xrightarrow{\sim} R\Gamma(\overline{\mathfrak{X}}_{G},\mathcal{O}/\varpi^k)\otimes^{\mathbf{L}}_{\mathcal{O}/\varpi^k}\mathcal{V}^{\bullet},
\end{equation}
\begin{equation*}
    R\Gamma(\partial\mathfrak{X}_{G},\mathcal{V}^{\bullet})\xrightarrow{\sim} R\Gamma(\partial\mathfrak{X}_{G},\mathcal{O}/\varpi^k)\otimes^{\mathbf{L}}_{\mathcal{O}/\varpi^k}\mathcal{V}^{\bullet}
\end{equation*}
in $D^b_{\textnormal{sm}}(G^S\times K_{G,S},\mathcal{O}/\varpi^k)$ where they define the derived tensor product by taking $\mathcal{O}/\varpi^k$-flat resolutions of $\mathcal{V}^{\bullet}$ in the bounded above derived category.

Therefore, by taking derived $K_G$-invariants of \eqref{Eq: completed cohomology complex} and applying Frobenius reciprocity, we obtain
\begin{equation*}
R\Gamma\left(K_G,R\Gamma(\overline{\mathfrak{X}}_G,\mathcal{V}/\varpi^k)\right),R\Gamma\left(K_G,R\Gamma(\partial\mathfrak{X}_G,\mathcal{V}/\varpi^k)\right)\in D^+\left(\mathcal{H}(G,\mathcal{V})\right)
\end{equation*}
where $\mathcal{H}(G,\mathcal{V}):=\textnormal{End}_{G(\mathbf{A}_F^{\infty})}(\textnormal{c-Ind}_{K_G}^{G(\mathbf{A}_F^{\infty})}\mathcal{V})$.
Moreover, by \cite[Proposition 2.1.3]{CN23} there is an equivalence of functors
\begin{equation*}
R\Gamma(K_G,R\Gamma(\overline{\mathfrak{X}}_G,-))\cong
\end{equation*}
\begin{equation*}
     R\Gamma(\overline{X}_{K_G}^G,-): D^+\left(\textnormal{Sh}_{G^S\times K_{G,S}}(\overline{\mathfrak{X}}_G, \mathcal{O}/\varpi^k)\right)\to D^+(\mathcal{O}/\varpi^k),
\end{equation*}
and the analogous claim holds for the boundary. As a result, the cohomology groups
\begin{equation*}
    H^i(X_{K_G}^G,\mathcal{V}/\varpi^k),\textnormal{ }H^i_c(X_{K_G}^G,\mathcal{V}/\varpi^k)\textnormal{ and }H^i_{\partial} (X_{K_G}^G,\mathcal{V}/\varpi^k):=H^i(\partial X_{K_G}^G,\mathcal{V}/\varpi^k)
\end{equation*} admit natural left actions of $\mathcal{H}(G,\mathcal{V})$.

Consider a non-empty finite subset $T\subset  S_p(F)$, a good subgroup $K_G\leq G(\mathbf{A}_F^{\infty})$, an $\mathcal{O}[K_G^T]$-module $\mathcal{V}$ finite over $\mathcal{O}$ and
$?\in\{\emptyset,c,\partial\}$. For $i\geq 0$, we define partially completed cohomology
\begin{equation}\label{Eq: completed coohmology}
    \widetilde{H}^i_{?}(K_G^T,\mathcal{V}):=\varprojlim_k\varinjlim_{K_{G,T}}H^i_?(X_{K_G^TK_{G,T}}^G,\mathcal{V}/\varpi^k).
\end{equation}

These are $\varpi$-adically admissible representations of $G_T:= \prod_{v \in T}G(F_v)$ in the sense of \cite[Definition 2.4.6]{Eme10}, equipped with a commuting action of $\mathcal{H}(G^T,\mathcal{V}):=\textnormal{End}_{G^T}(\textnormal{c-Ind}_{K_G^T}^{G^T}\mathcal{V})$.

Finally, by \cite[Lemma 2.1.7]{CN23}, the  complexes \eqref{Eq: completed cohomology complex} realise partially completed cohomology in the following sense. For integers $k\geq 1$, $i\geq 0$, we have $\mathcal{H}(G^T,\mathcal{V})$-equivariant isomorphisms of smooth admissible $(\mathcal{O}/\varpi^k)[G_T]$-modules
\begin{equation*}
H^i\left(R\Gamma\left(K_G^T,R\Gamma(\overline{\mathfrak{X}}_G,\mathcal{V}/\varpi^k)\right)\right)\xrightarrow{\sim}\widetilde{H}^i(K^T_G,\mathcal{V}/\varpi^k),
\end{equation*}
\begin{equation*}
H^i\left(R\Gamma\left(K_G^T,R\Gamma(\partial\mathfrak{X}_G,\mathcal{V}/\varpi^k)\right)\right)\xrightarrow{\sim}\widetilde{H}^i_{\partial}(K^T_G,\mathcal{V}/\varpi^k).
\end{equation*}

\subsubsection{The Borel--Serre boundary} Assume now that $G$ is a connected reductive group. By \cite[Lemma 3.10]{NT16}, for every good subgroup $K_G\leq G(\mathbf{A}_{F}^{\infty})$, we have a Hecke equivariant decomposition
\begin{equation*}
    \partial X_{K_G}^G=\coprod_{[P]}\partial X_{K_G}^P
\end{equation*}
into locally closed subspaces labelled by representatives of the set of $G(F)$-conjugacy classes of proper rational parabolic subgroups of $G$ with closure relations given by
\begin{equation*}
    \overline{\partial X_{K_G}^P}=\coprod_{[Q]\leq[P]}\partial X_{K_G}^Q,
\end{equation*}
where we run over representatives $Q$ that can be conjugated into $P$.
Moreover, the inclusion $\partial X_{K_{G}}^P\hookrightarrow\overline{\partial X_{K_G}^P}$ is a homotopy equivalence.

By passing to the limit over good subgroups,  we obtain a $G(\mathbf{A}_{F}^{\infty})$-equivariant decomposition
\begin{equation*}
    \partial \mathfrak{X}_G=\coprod_{[P]}\partial\mathfrak{X}_G^P.
\end{equation*}
By the proof of \cite[Proposition 4.1.4]{CN23}, we have the formula
\begin{equation*}
    \partial\mathfrak{X}_G^P= \left(\mathfrak{X}_P\times G(\mathbf{A}_{F}^{\infty})\right)/P(\mathbf{A}_F^{\infty}).
\end{equation*}
Moreover, the closure relations are given by
\begin{equation*}
\overline{\partial\mathfrak{X}_G^P}=\coprod_{[Q]\leq [P]}\partial\mathfrak{X}_G^Q= \left(\overline{\mathfrak{X}}_P\times G(\mathbf{A}_{F}^{\infty})\right)/P(\mathbf{A}_{F}^{\infty}),
\end{equation*}
and the embedding $\partial\mathfrak{X}_G^P\hookrightarrow \overline{\partial\mathfrak{X}_G^P}$ is a homotopy equivalence.

We will need the following result.
\begin{Prop}\label{Prop: Borel--Serre stratum}
    Let $S$ be a finite set of finite places of $F$ containing all places $v$ where $G\times_FF_v$ does \textit{not} admit a reductive model over $\mathcal{O}_{F_v}$. Then, for any $F$-rational parabolic subgroup $P=M\ltimes N\leq G$, good subgroup $K_G\leq G(\mathbf{A}_F^{\infty})$, and an $\mathcal{O}/\varpi^k[ K_{G,S}]$-module $\mathcal{V}$ of finite cardinality, we have isomorphisms
    \begin{equation*}
        R\Gamma\left(K_{G,S},R\Gamma(\partial\mathfrak{X}_G^P,(j_!)\mathcal{V})\right)\xrightarrow{\sim}\bigoplus_{[g]\in P_S\setminus G_S/K_{G,S}}\textnormal{Ind}_{P^S}^{G^S}R\Gamma\left(K_{P,g,S},R\Gamma(\overline{\mathfrak{X}}_P,(j_!)\mathcal{V})\right)\xrightarrow{\sim}
    \end{equation*}
    \begin{equation*}
        \bigoplus_{[g]\in P_S\setminus G_S/K_{G,S}}\textnormal{Ind}_{P^S}^{G^S}R\Gamma\left(K_{M,g,S},R\Gamma\left(\overline{\mathfrak{X}}_M,(j_!)R\Gamma(K_{N,g,S},\mathcal{V})\right)\right)
    \end{equation*}
    in $D^+_{\textnormal{sm}}(G^S,\mathcal{O}/\varpi^k)$,
    where $K_{P,g}=P(\mathbf{A}_{F}^{\infty})\cap gK_Gg^{-1}$, $K_{M,g}=\im\left(K_{P,g}\to M(\mathbf{A}_{F}^{\infty})\right)$, $K_{N,g}=N(\mathbf{A}_F^{\infty})\cap gK_Gg^{-1}$ and $j:\partial\mathfrak{X}_G^P\hookrightarrow \overline{\partial\mathfrak{X}_G^P}$ is the canonical open embedding.
\end{Prop}
\begin{proof}
    Noting that the proof of \cite[Lemma 2.3.15]{CN23} works for any equivariant sheaf in place of the trivial one, we obtain the first isomorphism in the case of cohomology without support condition. In the case of compactly supported cohomology one further uses that $j_!$ commutes with restriction along $\overline{\mathfrak{X}}_P\to \overline{\partial \mathfrak{X}_G^P}$, $x\mapsto [x,1]$.

    To see the second isomorphism, we compute in $D^+_{\textnormal{sm}}(P^S,\mathcal{O}/\varpi^k)$
    \begin{equation*}
        R\Gamma\left(K_{P,g,S},R\Gamma(\overline{\mathfrak{X}}_P,(j_!)\mathcal{V})\right)\cong 
    \end{equation*}
    \begin{equation*}
        R\Gamma\left(K_{M,g,S},R\Gamma\left(K_{N,g,S},R\Gamma(\overline{\mathfrak{X}}_P,(j_!)\mathcal{V})\right)\right)\cong 
    \end{equation*}
    \begin{equation*}
        R\Gamma\left(K_{M,g,S},R\Gamma\left(K_{N,g,S},R\Gamma(\overline{\mathfrak{X}}_P,(j_!)\mathcal{O}/\varpi^k)\otimes_{\mathcal{O}/\varpi^k}^{\mathbf{L}} \mathcal{V}\right)\right)\cong  
    \end{equation*}
    \begin{equation*}
        R\Gamma\left(K_{M,g,S},R\Gamma\left(K_{N,g,S},R\Gamma(\overline{\mathfrak{X}}_M,(j_!)\mathcal{O}/\varpi^k)\otimes_{\mathcal{O}/\varpi^k}^{\mathbf{L}} \mathcal{V}\right)\right)\cong
    \end{equation*}
    \begin{equation*}
        R\Gamma\left(K_{M,g,S},R\Gamma(\overline{\mathfrak{X}}_M,(j_!)\mathcal{O}/\varpi^k)\otimes_{\mathcal{O}/\varpi^k} ^{\mathbf{L}}R\Gamma\left(K_{N,g,S},\mathcal{V}\right)\right)\cong 
    \end{equation*}
    \begin{equation*}
        R\Gamma\left(K_{M,g,S},R\Gamma\left(\overline{\mathfrak{X}}_M,(j_!)R\Gamma(K_{N,g,S},\mathcal{V})\right)\right).
    \end{equation*}
    The second isomorphism follows from the formula $j_!\mathcal{V}=j_!(\mathcal{O}/\varpi^k)\otimes_{\mathcal{O}/\varpi^k}\mathcal{V}$ and the projection formula. The third isomorphism follows from the proof of \cite[Lemma 4.1.6]{CN23} as in \cite[Lemma 3.2]{Hev26}. The last isomorphism follows from the projection formula and the formula $j_!R\Gamma(K_{N,g,S},\mathcal{V})=j_!(\mathcal{O}/\varpi^k)\otimes_{\mathcal{O}/\varpi^k}^{\mathbf{L}}R\Gamma(K_{N,g,S},\mathcal{V})$.
\end{proof}

\subsection{Quasisplit unitary groups and their maximal parabolic subgroups}
Let $F/\mathbf{Q}$ be a CM field with maximal totally real subfield $F^+\leq F$ and denote by $c\in \textnormal{Gal}(F/F^+)$ the non-trivial element. We assume the following.
\begin{ass}\label{ass_CMfieldassumption}The CM field $F$ contains an imaginary quadratic subfield $F_0\leq F$ in which $p$ splits.
\end{ass}
In particular, we can and do fix a decomposition $S_p(F)=\widetilde{S}_p\coprod \widetilde{S}_p^c$ of the set of $p$-adic places of $F$.
 Let $E\leq \overline{\mathbf{Q}}_p$ be a subfield, finite over $\mathbf{Q}_p$, such that $\Hom(F,E)=\Hom(F,\overline{\mathbf{Q}}_p)$ and denote by $\mathcal{O}$ its ring of integers, $\varpi\in \mathcal{O}$ a choice of uniformiser and $k=\mathcal{O}/(\varpi)$ its residue field.

Fix an integer $n\geq 1$, and let $G=G_n=\textnormal{Res}_{\mathcal{O}_F/\mathcal{O}_{F^+}}\textnormal{GL}_n$. Given a finite set $S$ of finite places of $F^+$, containing $S_p(F^+)$, and an $S$-good subgroup $K$ of $G(\mathbf{A}_{F^+}^{\infty})$, we set $\mathbf{T}^S=\mathbf{T}^S_n = \mathcal{H}(G(\mathbf{A}_{F^+}^{\infty, S}), K^S) \otimes_\mathbf{Z}\mathcal{O}$.

For $m\geq 1$, let $\Psi_{m}$ denote the $m \times m$ matrix with $1$s on the anti-diagonal and $0$s elsewhere, and let $J_m$ denote the $2m \times 2m$ matrix $J_m = \left( \begin{smallmatrix} 0 & \Psi_m \\ -\Psi_m & 0 \end{smallmatrix}\right)$. We introduce the group scheme $\widetilde{G}_m$ over $\mathcal{O}_{F^+}$ whose functor of points is given by
\[ \widetilde{G}_m(R) = \{ g \in \GL_{2m}(R \otimes_{\mathcal{O}_{F^+}} \mathcal{O}_F) | {}^t g J_{m} g^c = J_{m} \}. \]
We write $\widetilde{T}_m \leq \widetilde{B}_m \leq \widetilde{G}_m$ for the subgroups of diagonal and upper-triangular matrices, respectively. After extension to $F^+$, $\widetilde{G}_m$ becomes a reductive group scheme and $\wt{T}_m, \wt{B}_m$ a maximal torus and Borel subgroup.

Using that each $p$-adic place of $F^+$ splits in $F$, we define coefficient systems for the group $\widetilde{G}_m$ coming from algebraic representations. We have an identification
\[ \prod_{v \in \widetilde{S}_p} \iota_v \colon \widetilde{G}_{m}(F^+ \otimes_\mathbf{Q} \mathbf{Q}_p) \cong \prod_{v \in \widetilde{S}_p} \GL_{2m}(F_v) \]
induced by the choice of $\widetilde{S}_p\subset S_p(F)$.
Let $\widetilde{I}_p \subset \Hom(F, E)$ be the set of embeddings inducing a place of $\widetilde{S}_p$. We identify the character group $X^{\ast}((\textnormal{Res}_{F^+ / \mathbf{Q}} \widetilde{T}_m)_E)$ with $(\mathbf{Z}^{2m})^{\widetilde{I}_p}$, and the subset of $(\textnormal{Res}_{F^+ / \mathbf{Q}} \widetilde{B}_m)_E$-dominant characters with the subset $ (\mathbf{Z}^{2m}_+)^{\widetilde{I}_p}\subset (\mathbf{Z}^{2m})^{\widetilde{I}_p}$. If $\widetilde{\lambda} \in (\mathbf{Z}^{2m}_+)^{\widetilde{I}_p}$, then we define the associated highest weight representation $V_{\widetilde{\lambda}} = \otimes_{\tau \in \widetilde{I}_p} V_{\widetilde{\lambda}_\tau}$ of $(\textnormal{Res}_{F^+/\mathbf{Q}}\widetilde{G}_m)(\mathbf{Q}_p)$ as in e.g. \cite[\S5.4.1]{Aca25}. For $\tau\in\widetilde{I}_p$ inducing a place $\Bar{v}$, we will denote by $\mathcal{V}_{\widetilde{\lambda}_{\tau}}$ a choice of $\widetilde{G}_{m}(\mathcal{O}_{F^+_{\Bar{v}}})$-stable $\mathcal{O}$-lattice and by $\mathcal{V}_{\widetilde{\lambda}}\subset V_{\widetilde{\lambda}}$ a choice of $(\textnormal{Res}_{F^+/\mathbf{Q}}\widetilde{G}_m)(\mathbf{Z}_p)$-stable $\mathcal{O}$-lattice of the form $\mathcal{V}_{\widetilde{\lambda}}=\otimes_{\tau}\mathcal{V}_{\widetilde{\lambda}_{\tau}}$. More generally, for a subset of $p$-adic places $T\subseteq S_p(F^+)$, we write
$\widetilde{I}_T \subseteq \widetilde{I}_p$ and
$\widetilde{I}^T\subseteq \widetilde{I}_p$ for the subsets of embeddings inducing a place lying \textit{inside} and \textit{outside} of $T$, respectively. For elements $\widetilde{\lambda}_T\in (\mathbf{Z}_+^{2m})^{\widetilde{I}_T}$ and $\widetilde{\lambda}^T\in (\mathbf{Z}_+^{2m})^{\widetilde{I}^T}$, we write $\mathcal{V}_{\widetilde{\lambda}_T}=\otimes_{\tau\in \widetilde{I}_T}\mathcal{V}_{\widetilde{\lambda}_{\tau}}$ and $\mathcal{V}_{\widetilde{\lambda}^T}=\otimes_{\tau\in \widetilde{I}^T}\mathcal{V}_{\widetilde{\lambda}_{\tau}}$, respectively, and treat them as $\mathcal{O}[(\textnormal{Res}_{F^+/\mathbf{Q}}\widetilde{G}_m)(\mathbf{Z}_p)]$-modules via inflation.
\begin{Rem}\label{Rem: lattice notation}
    We note that in this article $\mathcal{V}_{\widetilde{\lambda}_{\tau}}$ can be any choice of $\mathcal{O}$-lattice as opposed to in, for instance, \cite{ACC23} where it denotes the lattice obtained via the dual Weyl module.
\end{Rem}
\begin{Def}\label{Def: matched with def}
    Given $\widetilde{\lambda}_T\in (\mathbf{Z}_+^{2(m+n)})^{\widetilde{I}_T}$, we say that $\left((\lambda_v,\lambda_{v^c}),\widetilde{\mu}_{\overline{v}}\right)\in (\mathbf{Z}_+^n)^{\widetilde{I}_T\sqcup \widetilde{I}_T^c}\times (\mathbf{Z}_+^{2m})^{\widetilde{I}_T}$ is \textit{matched with} $\widetilde{\lambda}_T$ if, for every $\tau\in \widetilde{I}_T$, we have
    \begin{equation*}
       (-\lambda_{\tau c,n},\cdots,-\lambda_{\tau c,1},\widetilde{\mu}_{\tau,1},\cdots,\widetilde{\mu}_{\tau, 2m},\lambda_{\tau,1},\cdots,\lambda_{\tau,n})=(\widetilde{\lambda}_{\tau,1},\cdots,\widetilde{\lambda}_{\tau,2(m+n)}).
    \end{equation*}
\end{Def}

Let $S$ be a finite set of finite places of $F^+$, containing $S_p(F^+)$ and the ramified places of $F^+/\mathbf{Q}$. For an $S$-good subgroup $\widetilde{K}$ of $\widetilde{G}_m(\mathbf{A}_{F^+}^\infty)$, we set $\widetilde{\mathbf{T}}^S_m = \mathcal{H}(\widetilde{G}_m(\mathbf{A}_{F^+}^{\infty, S}), \widetilde{K}^{S}) \otimes_\mathbf{Z} \mathcal{O}$. 

Write $P_m\leq \widetilde{G}_{m+n}$ for the subgroup of block upper-triangular matrices with diagonal blocks of size $n,2m,n$, let $M_m\leq P_m$ be the subgroup of block diagonal matrices and $U_m\leq P_m$ be the kernel of the projection $P_m\to M_m$. After extension of scalars to $F^+$, we obtain a Levi decomposition $P_m=M_m\ltimes U_m$. Note that, after base change to $F^+$, $P_m$ becomes a maximal parabolic subgroup of $\wt{G}_{m+n}$. The formula
\begin{equation*}
    g =  \begin{pmatrix}  A_{1,1} & 0 & 0 \\ 0 & A_{2,2} & 0 \\ 0 & 0 & A_{3,3} \end{pmatrix} \in M_m(R) \mapsto (A_{3,3}, A_{2,2}) \in \GL_n(R \otimes_{\mathcal{O}_{F^+}} \mathcal{O}_F)\times \widetilde{G}_m(R)
\end{equation*}
identifies $M_m$ with $G\times  \widetilde{G}_m$.

For a finite set $S$ of finite places of $F^+$, containing $S_p(F^+)$, we have an identification
\begin{equation*}
    \mathcal{H}\left(M_m(\mathbf{A}_{F^+}^{\infty, S}),M_m(\widehat{\mathcal{O}}_{F^+}^S)\right)\otimes_{\mathbf{Z}}\mathcal{O}\cong \mathbf{T}^S\otimes_{\mathcal{O}}\widetilde{\mathbf{T}}_m^S.
\end{equation*}
We set $\mathcal{S}_m:\widetilde{\mathbf{T}}_{m+n}^S\to \mathbf{T}^S\otimes_{\mathcal{O}}\widetilde{\mathbf{T}}_m^S$ to be the unnormalised Satake transform (cf. \cite[\S2.2.6]{NT16}).

\subsection{Automorphic Galois representations}
We keep the notation from the previous subsection and impose the following additional condition on $S$.
\begin{ass}\label{assn_setofbadprimes}
    For $\Bar{v}\notin S$ with residue characteristic $\ell$, either $\ell$ is unramified in $F$ and $S$ contains no $\ell$-adic places, or $\ell$ splits in some imaginary quadratic subfield of $F$.
\end{ass}
For a finite place $v$ of $F$ lying above a place outside of $S$, let $P_v(X)\in \mathbf{T}^S[X]$ be the degree $n$ Hecke polynomial as in \cite[\S4]{NT16}. It is characterised by the following property: after specialising at $\mathbf{T}^S\to \overline{\mathbf{Q}}_p$ corresponding to an irreducible unramified $\overline{\mathbf{Q}}_p$-representation $\pi_v$ of $\textnormal{GL}_n(F_v)$, it yields the characteristic polynomial of a geometric Frobenius acting on $\textnormal{rec}^T_{F_v}(\pi_v)$.

Similarly, for a finite place $\overline{v}\notin S$ with a place $v$ of $F$ above it, let $\widetilde{P}_{m,v}(X)\in \widetilde{\mathbf{T}}_m^S[X]$ denote the degree $2m$ Hecke polynomial introduced after \cite[Proposition-Definition 5.3]{NT16}. It is characterised by the following property: After specialising at $\widetilde{\mathbf{T}}^S_m\to \overline{\mathbf{Q}}_p$ corresponding to an irreducible unramified $\overline{\mathbf{Q}}_p$-representation $\sigma_{\overline{v}}$ of $\widetilde{G}_m(F^+_{\overline{v}})$, it yields the characteristic polynomial of a geometric Frobenius acting on $\textnormal{rec}^T_{F_v}(\pi_v)$ for the base change $\pi_v$ to $\textnormal{GL}_{2m}(F_v)$ of $\sigma_{\ol{v}}$.

In the following, for a monic polynomial $f(X)$ of degree $d$ with unit constant term $a_0$, we set $f^{\vee}(X)=a_0^{-1}X^df(X^{-1})$, the monic polynomial with constant term $a_0^{-1}$ and with roots given by the reciprocals of the roots of $f(X)$.
\begin{Lemma}\label{Lem: effect of Satake transform}
    For a finite place $v$ of $F$ lying above a place outside of $S$, we have
    \begin{equation*}
        \mathcal{S}_m(\widetilde{P}_{m+n,v}(X))=P_v(X)q_v^{2mn}\widetilde{P}_{m,v}(q_v^{-n}X)q_{v}^{n(2(m+n)-1)}P_{v^c}^{\vee}(q_{v}^{1-2(m+n)}X)
    \end{equation*}
    in $(\mathbf{T}^S\otimes_{\mathcal{O}}\widetilde{\mathbf{T}}_m^S)[X]$.
\end{Lemma}
\begin{proof}
    By specialising at $\overline{\mathbf{Q}}_p$-points of $\mathbf{T}^S\otimes_{\mathcal{O}}\widetilde{\mathbf{T}}_m^S$, one can compute this using the characterising property of the polynomials involved. In particular, the computation follows from the following two formulas.
    
 If $\Bar{v}$ is split in $F$, $\pi=\pi_v\otimes \pi_{v^c}$ is an unramified principal series $\overline{\mathbf{Q}}_p$-representation of $G(F^+_{\Bar{v}})=\textnormal{GL}_n(F_v)\times \textnormal{GL}_n(F_{v^c})$, $\sigma$ is an unramified principal series $\overline{\mathbf{Q}}_p$-representation of\footnote{Here we take the identification $\iota_v$.} $\widetilde{G}_m(F^+_{\Bar{v}})=\textnormal{GL}_{2m}(F_v)$, and $\wt{\Pi}$ is the unramified subquotient of $\textnormal{Ind}_{P_m(F^+_{\Bar{v}})}^{\widetilde{G}_{m+n}(F^+_{\Bar{v}})}\pi\otimes \sigma$ with unramified base change $\Pi$ to $\textnormal{GL}_{2(m+n)}(F_v)$, we have
        \begin{equation*}
            \textnormal{rec}^T_{F_v}(\Pi)\cong \textnormal{rec}^T_{F_v}(\pi_v)\oplus \textnormal{rec}^T_{F_v}(\sigma)|\cdot|^{-n}_{F_v}\oplus \textnormal{rec}^T_{F_v}(\pi_{v^c})^{\vee}|\cdot|^{1-2(m+n)}_{F_v}.
        \end{equation*}

If $\Bar{v}$ is inert in $F$, $\pi$ is an unramified principal series $\overline{\mathbf{Q}}_p$-representation of $G(F^+_{\Bar{v}})=\textnormal{GL}_n(F_v)$, $\widetilde{\sigma}=I(\chi_1,\cdots,\chi_m)$ is an unramified principal series $\overline{\mathbf{Q}}_p$-representation of $\widetilde{G}_m(F^+_{\Bar{v}})$, with unramified base change $\sigma=I(\chi_1,\cdots,\chi_m,\chi_m^{-1},\cdots,\chi_1^{-1})$ along $F_v/F^+_{\Bar{v}}$ and $\widetilde{\Pi}$ is the unramified subquotient of $\textnormal{Ind}_{P_m(F^+_{\Bar{v}})}^{\widetilde{G}_{m+n}(F^{+}_{\Bar{v}})}\pi\otimes \widetilde{\sigma}$ with unramified base change $\Pi$ along $F_v/F^+_{\Bar{v}}$, we have
\begin{equation*}
    \textnormal{rec}^T_{F_v}(\Pi)\cong \textnormal{rec}^T_{F_v}(\pi)\oplus \textnormal{rec}^T_{F_v}(\sigma)|\cdot|^{-n}\oplus \textnormal{rec}^T_{F_v}(\pi)^{\vee,c}|\cdot |^{1-2(m+n)}.
\end{equation*}

\end{proof}

We now collect various conditions on maximal ideals of Hecke algebras that we need.

\begin{Def}
\label{Def: conditions on maximal ideals of Hecke algebras}
\begin{itemize}
    \item We say that a maximal ideal $\widetilde{\mathfrak{m}}\leq \widetilde{\mathbf{T}}^S_m$ is \textit{automorphic} if, for some $S$-good subgroup $\widetilde{K}\leq \widetilde{G}_m(\mathbf{A}_{F^+}^{\infty})$, it is in the support of $H^{\ast}(X_{\widetilde{K}}^{\widetilde{G}_m},k)$.
    \item We say that a maximal ideal $\widetilde{\mathfrak{m}}\leq \widetilde{\mathbf{T}}^S_m$ is of \textit{Galois type} if there exists a continuous semi-simple Galois representation $\overline{\rho}_{\widetilde{\mathfrak{m}}}:G_{F,S}\to\textnormal{GL}_{2m}(\widetilde{\mathbf{T}}^S_m/\widetilde{\mathfrak{m}})$ satisfying the following.
    \begin{itemize}
        \item For all finite places $v$ of $F$, not lying above $S$, the characteristic polynomial of $\overline{\rho}_{\widetilde{\mathfrak{m}}}(\textnormal{Frob}_v)$ is $\widetilde{P}_{m,v}(X)\mod{\widetilde{\mathfrak{m}}}$.
    \end{itemize}
    \item Given a maximal ideal $\widetilde{\mathfrak{m}}\leq \widetilde{\mathbf{T}}^S_m$ of Galois type, we say that it is \textit{non-Eisenstein} if $\overline{\rho}_{\widetilde{\mathfrak{m}}}$ is absolutely irreducible.
    \item Given a maximal ideal $\widetilde{\mathfrak{m}}\leq \widetilde{\mathbf{T}}^S_m$ of Galois type, we say that it is \textit{decomposed generic} if there exists a rational prime $q$ that splits completely in $F$ such that, for every finite place $w| q$ of $F$, writing $\{\alpha_1,\cdots,\alpha_{2m}\}$ for the eigenvalues of $\overline{\rho}_{\widetilde{\mathfrak{m}}}(\textnormal{Frob}_{w})$, we have $\alpha_i/\alpha_j\neq q$ for $1\leq i\neq j\leq 2m$.
\end{itemize}
\end{Def}
We have analogous notions for maximal ideals $\mathfrak{m}\leq \mathbf{T}^S$ with the cohomology of $G$-locally symmetric spaces and the polynomials $P_v(X)$ appearing in the definitions.

\begin{Rem}
    The landmark work of Scholze \cite{Sch15} shows that, under our running assumptions \ref{ass_CMfieldassumption} and \ref{assn_setofbadprimes}, every automorphic maximal ideal $\mathfrak{m}\leq \mathbf{T}^S$ and $\widetilde{\mathfrak{m}}\leq \widetilde{\mathbf{T}}^S_m$, respectively, is of Galois type. We also note the special case of an automorphic maximal ideal coming from a classical automorphic representation. For instance, consider an isomorphism $\iota:\overline{\mathbf{Q}}_p\xrightarrow{\sim}\mathbf{C}$ and a $\textnormal{GL}_{2m}(\widehat{\mathcal{O}}_F^S)$-spherical conjugate self-dual regular algebraic cuspidal automorphic representation $\Pi$ of $\textnormal{GL}_{2m}(\mathbf{A}_F)$. By \cite[Corollary 2.5.9]{Mok15}, it descends to a cohomological cuspidal automorphic representation $\widetilde{\Pi}$ of $\widetilde{G}_m$. Acting with $\widetilde{\mathbf{T}}^S_m$ on $\iota^{-1}\widetilde{\Pi}^S$ yields a $\overline{\mathbf{Z}}_p$-point of $\widetilde{\mathbf{T}}^S_m$ and the corresponding maximal ideal will be automorphic by \cite[Theorem 18]{Fr98}. Moreover, it is of Galois type by the collective effort of several mathematicians, starting with the work of Clozel and Kottwitz.
\end{Rem}

We briefly summarize the facts about automorphic Galois representations for $\wt{G}_m$ that we need.

\begin{Th}
\label{Th: automorphic Galois representations for the unitary group}
Assume that $F$ satisfies Assumption \ref{ass_CMfieldassumption} and $S$ satisfies Assumption \ref{assn_setofbadprimes}.
Let $\widetilde{\lambda}\in (\mathbf{Z}_+^{2m})^{\widetilde{I}_p}$ be a cohomologically cuspidal weight (in the sense of \cite[Definition 5.4.10]{Aca25}) and $\widetilde{K}\leq \widetilde{G}_m(\mathbf{A}_{F^+}^{\infty})$ be an $S$-good subgroup. Then the following hold.
    
\begin{itemize}
\item The cohomology group 
\begin{equation*}
    H^{d_{m}}(X^{\widetilde{G}_m}_{\widetilde{K}},\mathcal{V}_{\widetilde{\lambda}})[1/p]
\end{equation*}
is a semisimple $\widetilde{\mathbf{T}}_m^S[1/p]$-module, where $d_m = m^2[F^+:\Q]$.
\item For any $\mathcal{O}$-algebra homomorphism \begin{equation*}
    x:\widetilde{\mathbf{T}}_{m}^S\left(H^{d_{m}}(X^{\widetilde{G}_m}_{\widetilde{K}}, \mathcal{V}_{\widetilde{\lambda}})\right)\to \overline{\mathbf{Q}}_p,
\end{equation*}
there exists a continuous $2m$-dimensional determinant $\widetilde{D}_x:G_{F,S}\to\overline{\mathbf{Q}}_p$ with corresponding semisimple Galois representation $\widetilde{\rho}_x$ satisfying the following properties.
    \begin{enumerate}
        \item For a finite place $v$ of $F$ not lying above $S$, $\widetilde{D}_x(X-\textnormal{Frob}_v)=x(\widetilde{P}_{m,v}(X))$ in $\overline{\mathbf{Q}}_p[X]$.
    \item For $v\in \widetilde{S}_p$ lying over a place $\Bar{v}$ of $F^+$ with $\widetilde{K}_{\Bar{v}}=\widetilde{\textnormal{Iw}}_{\Bar{v}}$, then the Galois representation $\widetilde{\rho}_x|_{G_{F_v}}$ is semi-stable with labelled Hodge--Tate weights
    \begin{equation*}
        \textnormal{HT}(\widetilde{\rho}_x |_{G_{F_v}})=\{\wt{\lambda}_{\tau, 1}+2m-1,\dots,\wt{\lambda}_{\tau, 2m}\}_{\tau \in \wt{I}_{\Bar{v}}}.
    \end{equation*}
    \end{enumerate}
\end{itemize}
\end{Th}
\begin{proof}
    See the discussion after \cite[Definition 5.4.10]{Aca25}, \cite[Theorem 2.3.3, Theorem 2.4.11]{ACC23} and references therein.
\end{proof}

We need to define a version of the so-called big Hecke algebras (first defined in \cite{GN20}) which is suited for partially completed (co)homology.

Let $m\geq 1$ be an integer, $S$ be a finite set of places containing all of $S_p(F^+)$, and let $\wt{K} \leq \wt{G}_m(\wh{\mc{O}}_{F^+})$ be an $S$-good subgroup. For a non-empty subset $T \subset S_p(F^+)$, we define 
the associated big Hecke algebra by

\[
\widetilde{\T}^S_m(\wt{K}^T) := \varprojlim_{\wt{L}_T,k }\widetilde{\T}^S_m\left(R\Gamma(X_{\widetilde{K}^T\widetilde{L}_T}^{\widetilde{G}_m},\mathcal{O}/\varpi^k)\right).
\]
Note that there is a natural surjection $\widetilde{\T}^S_m(\wt{K}^p) \twoheadrightarrow \widetilde{\T}^S_m(\wt{K}^T)$, where $\widetilde{\T}^S_m(\wt{K}^p) $ is the usual big Hecke algebra (implicitly using a duality statement).
\begin{Th}
\label{Th: Existence of group determinant for unitary group}
    There exists a unique group determinant $D: \mc{O}[G_{F,S}] \to \widetilde{\T}^{S}_m(\wt{K}^{T})$ such that for any $v$ lying above a place not in $S$, $D(X - \Frob_v) = \widetilde{P}_{m,v}(X)$.
\end{Th}
\begin{proof}
    The case of $T = S_p(F^+)$ follows from \cite[Theorem 6.5.1, Theorem 6.5.3]{CGH20} (these intermediate results, unlike the main result of \textit{loc. cit.}, do not need that $p$ splits completely), and the statement follows by composing with the natural surjection.
\end{proof}

In our arguments, we will need to explicitly construct some conjugate self-dual automorphic representation with a nice residual Galois representation.

\begin{Lemma}\label{Lem: auxiliary non-Eis dec gen form}
Let $q$ be a rational prime with $S_q(F^+)\cap S=\emptyset$ that splits completely in $F$.
For every $m\geq 1$ and every isomorphism $\iota:\overline{\mathbf{Q}}_p\xrightarrow{\sim}\mathbf{C}$, there exists a regular algebraic conjugate self-dual automorphic representation $\Pi$ of $\textnormal{GL}_{2m}(\mathbf{A}_{F})$ satisfying the following.
\begin{enumerate}
    \item For every $p$-adic place $v$ of $F$, $\Pi_v$ admits Iwahori-fixed vectors.
    \item After possibly enlarging $S$, so that $\Pi$ is $\textnormal{GL}_{2m}(\widehat{\mathcal{O}}_{F}^S)$-spherical, the (automorphic) maximal ideal $\widetilde{\mathfrak{m}}\leq \widetilde{\mathbf{T}}^S_m$ corresponding to $\iota^{-1}\Pi^{\infty}$ is non-Eisenstein and decomposed generic at $q$.
\end{enumerate}
    
\end{Lemma}
\begin{proof}
     By \cite[Lemma A.2.3]{BLGGT14}, we can take a cyclic CM extension $\widetilde{F}/F$ of degree $2m$ such that every place in $S_q(F)\coprod S_p(F)$ splits completely in $\widetilde{F}$. We claim that it suffices to construct a continuous character $\theta:G_{\widetilde{F}}\to  \overline{\mathbf{Z}}_p^{\times}$ satisfying the following conditions.
     \begin{enumerate}
         \item We have $\theta \theta^c=\varepsilon^{1-2m}_p$.
         \item The character $\theta$ is crystalline at all $p$-adic places.
         \item For any embedding $\tau:  F\hookrightarrow \overline{\mathbf{Q}}_p$, the $\widetilde{\tau}$-Hodge--Tate weights of $\theta$ for $\widetilde{\tau}:\widetilde{F}\hookrightarrow\overline{\mathbf{Q}}_p$ lifting $\tau$ are pairwise distinct.
         \item The mod $p$ reduction $\overline{\theta}$ is unramified at $q$ and, for every $w\in S_q(F)$, and $\widetilde{w}_1,\widetilde{w}_2\in S_w(\widetilde{F})$, we have $\overline{\theta}(\textnormal{Frob}_{\widetilde{w}_1})/\overline{\theta}(\textnormal{Frob}_{\widetilde{w}_2})\notin\{1,q,q^{-1}\}$.
     \end{enumerate}
Indeed, setting $\chi$ to be the Hecke character such that $r_{\chi,\iota}=\theta$, the automorphic induction $\Pi=\textnormal{AI}_{\widetilde{F}/F}(\chi)\otimes|\det|_F^{\frac{2m-1}{2}}$ will be conjugate self-dual by (i), algebraic by (ii) and regular by (iii). Moreover, $\Pi_v$ will have Iwahori-fixed vectors for all $v| p$ by (ii). Finally, by (iv), $\overline{r}_{\Pi,\iota}$ will be absolutely irreducible and decomposed generic at $q$.

To construct $\theta$, we first construct $\theta_0$ that satisfies (i), (ii), (iii) and is unramified at $S_q(\widetilde{F})$. The existence of such a character follows from \cite[ Lemma A.2.5, (1)]{BLGGT14} with $\mu=\varepsilon_p^{1-2m}$ and $S=S_q(\widetilde{F})\coprod S_p(\widetilde{F})$, noting that every $p$-adic place of $\widetilde{F}^+$ is unramified in $\widetilde{F}$ by Assumption \ref{ass_CMfieldassumption}. 

For $\widetilde{w}\in S_q(\widetilde{F})$, let $\alpha_{\widetilde{w}}=\overline{\theta}(\textnormal{Frob}_{\widetilde{w}})$ and write $S_q(\widetilde{F})=\widetilde{S}\coprod \widetilde{S}^c$. We can and do choose $(\beta_{\widetilde{w}})_{\widetilde{w}\in \widetilde{S}}\in \overline{\mathbf{F}}_p^{\widetilde{S}}$ such that, for every distinct place $\widetilde{w}_1,\widetilde{w}_2\in\widetilde{S}$, we have
\begin{equation}\label{eq: eigenvalue ratios}
    \beta_{\widetilde{w}_1}/\beta_{\widetilde{w}_2}\notin \{\alpha_{\widetilde{v}_1}/\alpha_{\widetilde{v}_2}q^{\epsilon}\mid \widetilde{v}_1,\widetilde{v}_2\in S_q(\widetilde{F}), \epsilon \in\{-1,0,+1\}\}.
\end{equation}
By Grunwald--Wang \cite[Chapter X, Theorem 5]{AT61}, we can define a finite order character $\theta_1:G_{\widetilde{F}}\to \overline{\mathbf{Z}}_p^{\times}$ that is unramified at $S_q(\widetilde{F})\coprod S_p(\widetilde{F})$, trivial at $\widetilde{S}^c$, and at $\widetilde{w}\in \widetilde{S}$ it has Frobenius eigenvalue $\beta_{\widetilde{w}}$.

We set $\theta=\theta_0(\theta_1/\theta_1^c)$ which will clearly satisfy (i), (ii) and (iii). Moreover, given $w\in S_q(\widetilde{F})$, its Frobenius eigenvalue at $\widetilde{w}\in S_w(\widetilde{F})$ will be given by either $\alpha_{\widetilde{w}}\beta_{\widetilde{w}}$, or $\alpha_{\widetilde{w}}\beta_{\widetilde{w}^c}^{-1}$, depending on whether $w$ is below $\widetilde{S}$ or $\widetilde{S}^c$. In particular, \eqref{eq: eigenvalue ratios} ensures that (iv) holds as well.
\end{proof}

\subsection{Partially completed cohomology}
Let $F$ and $E$ be as in the previous subsection. Let $S$ be a finite set of finite places of $F^+$ containing the $p$-adic places $S_p(F^+)$ and let $T\subset S_p(F^+)$ be a subset. For $m\geq 1$, let $d_m:=m^2[F^+:\mathbf{Q}]$, the middle cohomological degree for $\widetilde{G}_m$-locally symmetric spaces. 

The theorem below is a consequence of the celebrated vanishing theorem of Caraiani--Scholze \cite{CS19}.
\begin{Th}[Caraiani--Scholze]\label{th_CSvanishing}
    Let $m\geq 1$ be an integer and $\widetilde{\mathfrak{n}}\leq\widetilde{\mathbf{T}}^S_m$ be a \textit{decomposed generic} maximal ideal. Given an $S$-good subgroup $\widetilde{K}\leq \widetilde{G}_m(\mathbf{A}_{F^+}^{\infty})$ and an $\mathcal{O}[\widetilde{K}]$-module $\mathcal{V}$, finite over $\mathcal{O}$,
     \begin{equation*}
            H^i(X^{\widetilde{G}_m}_{\widetilde{K}},\mathcal{V})_{\widetilde{\mathfrak{n}}}=0\textnormal{ for }i<d_m,
        \end{equation*}
        \begin{equation*}
            H^i_c(X^{\widetilde{G}_m}_{\widetilde{K}},\mathcal{V})_{\widetilde{\mathfrak{n}}}=0\textnormal{ for }i>d_m.
        \end{equation*}
    
\end{Th}

As we do not wish to impose a genericity assumption (in the sense of \cite{CS19}) on $\mathfrak{m}$, we use the following theorem of \cite[\S2]{Aca25}.
\begin{Th}
\label{Th: Delta torsion vanishing}
    Let $q$ be a rational prime that splits completely in $F$ with $S_q(F^+)\cap S=\emptyset$. For every $m\geq 1$, there exists a Hecke operator $\Delta_q=\Delta_{m,q}\in \mathcal{H}(\widetilde{G}_m(F^+\otimes_{\mathbf{Q}}\mathbf{Q}_q),\widetilde{G}_m(\mathcal{O}_{F^+}\otimes_{\mathbf{Z}}\mathbf{Z}_q))$ satisfying the following.
    \begin{enumerate}
        \item For every $S$-good subgroup $\widetilde{K}\leq \widetilde{G}_m(\mathbf{A}_{F^+}^{\infty})$, and $\mathcal{O}[\widetilde{K}]$-module $\mathcal{V}$, finite over $\mathcal{O}$, we have
        \begin{equation*}
            \Delta_qH^i(X^{\widetilde{G}_m}_{\widetilde{K}},\mathcal{V})=0\textnormal{ for }i<d_m,
        \end{equation*}
        \begin{equation*}
            \Delta_qH^i_c(X^{\widetilde{G}_m}_{\widetilde{K}},\mathcal{V})=0\textnormal{ for }i>d_m.
        \end{equation*}
        \item Given a $\widetilde{G}_m(\widehat{\mathcal{O}}_{F^+}^S)$-spherical automorphic representation $\Pi$ of $\widetilde{G}_m$, $\Delta_q$ acts on $\Pi$ via non-zero scalars if and only if $\Pi_q$ is a generic unramified principal series representation of $\widetilde{G}_m(F^+\otimes_{\mathbf{Q}}\mathbf{Q}_q)$.
        \item For $m'\leq m$, $1\otimes \Delta_{m',q}\in \mathbf{T}^S_{m-m'}\otimes \widetilde{\mathbf{T}}^S_{m'} $ divides $\mathcal{S}_{m'}(\Delta_{m,q})$.
    \end{enumerate}
\end{Th}

The following is the key observation of this article. It will ensure that, for suitably chosen $T$ and $\widetilde{\mathfrak{m}}$, the generic part (in the sense of \cite[\S2]{Aca25}) of partially completed cohomology shares the desirable features of the generic part of completed cohomology. 

\begin{Lemma}\label{lem_keylemma}
    Let $m\geq n$ be an integer and $q$ be a rational prime that splits completely in $F$ with $S_q(F^+)\cap S=\emptyset$. Let $\widetilde{\mathfrak{m}}\leq \widetilde{\mathbf{T}}^S_{m+n}$ be an automorphic maximal ideal of the form $\widetilde{\mathfrak{m}}:=\mathcal{S}_m^{\ast}(\mathfrak{m},\widetilde{\mathfrak{n}})$ for maximal ideals $\mathfrak{m}\leq \mathbf{T}^S$ and $\widetilde{\mathfrak{n}}\leq \widetilde{\mathbf{T}}_m^S$ of Galois type, with the latter being non-Eisenstein. Then the following hold true. 
    \begin{enumerate}
        \item Given an $S$-good subgroup $\widetilde{K}^{T}\leq \widetilde{G}^{T}_{m+n}$, a weight $\widetilde{\lambda}^T\in (\mathbf{Z}_+^{2(m+n)})^{\widetilde{I}^T}$, and an integer $k\geq 1$, there exist integers $N_1\geq 0$, only depending on $m,n$ and $F$, and $N_2\geq 0$, only depending on $\widetilde{\lambda}^T$ and $\widetilde{K}^T$, such that we have
    \begin{equation*}
p^{N_2}\Delta_q^{N_1}\widetilde{H}_{\partial}^i(\widetilde{K}^{T},\mathcal{V}_{\widetilde{\lambda}^T}/\varpi^k)_{\widetilde{\mathfrak{m}}}=0,
    \end{equation*}
    for degrees
    \begin{equation*}
        i\geq\max_{n> n_0\geq 0}\left(d_{m+n_0}+d_{n-n_0}+\Sigma^{T}\left(n^2+4mn-(n_0^2+4mn_0)+2n_0(n-n_0)\right)\right),
    \end{equation*}
    where $\Sigma^T:=\sum_{\Bar{v}\in S_p(F^+)\setminus T}[F^+_{\Bar{v}}:\mathbf{Q}_p]$.
        \item If $\widetilde{\mathfrak{m}}$ is decomposed generic, then already $\widetilde{H}_{\partial}^i(\widetilde{K}^{T},\mathcal{V}_{\widetilde{\lambda}^T}/\varpi^k)_{\widetilde{\mathfrak{m}}}$ vanishes for degrees
        \begin{equation*}
            i\geq\max_{n>n_0\geq 0}\left(d_{m+n_0}+d_{n-n_0}+\Sigma^{T}\left(n^2+4mn-(n_0^2+4mn_0)+2n_0(n-n_0)\right)\right).
        \end{equation*}
    \end{enumerate}
\end{Lemma}
\begin{proof}
We prove (i) and only sketch the proof of (ii) at the end. We argue by ascending induction on $n\geq 0$ where we define the induction hypothesis for $n=0$ to be the following.

Given an automorphic non-Eisenstein maximal ideal $\widetilde{\mathfrak{m}}\leq \widetilde{\mathbf{T}}^S_m$, an $S$-good subgroup $\widetilde{K}^T\leq \widetilde{G}_m^T$, a weight $\widetilde{\lambda}^T$, and an integer $k\geq 1$, we have
\begin{equation*}
    \Delta_q\widetilde{H}^i_{(c)}(\widetilde{K}^T,\mathcal{V}_{\widetilde{\lambda}^T}/\varpi^k)_{\widetilde{\mathfrak{m}}}=0\textnormal{, for }i\neq d_m.
\end{equation*}
In particular, the $n=0$ case of the induction follows from Theorem \ref{Th: Delta torsion vanishing}. We assume that $n\geq 1$ and set $\mathcal{V}:=\mathcal{V}_{\widetilde{\lambda}^T}/\varpi^k$ for some $k\geq 1$.

For every compact open subgroup $\widetilde{K}_{T}\leq \widetilde{G}_{m+n,T}$, the closed embedding
    \begin{equation*}
        \bigcup_{0\leq m'<m}\overline{\partial X_{\widetilde{K}^{T}\widetilde{K}_{T}}^{P_{m'}}}\hookrightarrow \partial X_{\widetilde{K}^{T}\widetilde{K}_{T}}^{\widetilde{G}_{m+n}}
    \end{equation*}
    induces a $\widetilde{\mathbf{T}}^S_{m+n}$-equivariant triangle
    \begin{equation}\label{eqn_restriction}
        R\Gamma_c(\coprod_{Q\nleq P_{m'},0\leq m'< m}\partial X_{\widetilde{K}^{T}\widetilde{K}_{T}}^{Q},\mathcal{V})\to R\Gamma(\partial X_{\widetilde{K}^{T}\widetilde{K}_{T}}^{\widetilde{G}_{m+n}},\mathcal{V})\to 
    \end{equation}
    \begin{equation*}
        R\Gamma(\bigcup_{0\leq m'<m}\overline{\partial X_{\widetilde{K}^{T}\widetilde{K}_{T}}^{P_{m'}}},\mathcal{V}).
    \end{equation*}
    Using that $\widetilde{\mathfrak{n}}$ is non-Eisenstein and $n\leq m$, the proof of \cite[Theorem 2.4.2]{ACC23} shows that, after localisation at $\widetilde{\mathfrak{m}}$, the third member of the triangle \eqref{eqn_restriction} vanishes. 
    
    In particular, by filtering the LHS of \eqref{eqn_restriction} via excision triangles, it suffices to prove that, for $0\leq  n_0\leq n-1$ and an $F^+$-rational parabolic subgroup $Q=MU\leq P_{m+n_0}$ with Levi quotient $M=G_{n_1}\times\cdots\times G_{n_h}\times\widetilde{G}_{m+n_0}$, there exist $N_{Q,1}\geq 0$, only depending on $m,n$, and $F$ and $N_{Q,2}\geq 0$, only depending on $\widetilde{\lambda}^T$, and $\widetilde{K}^T$, such that the cohomology group
    \begin{equation*}
        H^i_{Q,(c)}:=\varinjlim_{\widetilde{K}_T}H^i_{(c)}(\partial X^Q_{\widetilde{K}^T\widetilde{K}_T},\mathcal{V})_{\widetilde{\mathfrak{m}}}
    \end{equation*}
    is killed by $p^{N_{Q,2}}\Delta_q^{N_{Q,1}}$ for
    \begin{equation*}
        i> \max_{n_0\geq s\geq 0}\left(d_{m+s}+d_{n-s}-1+\Sigma^{T}\left(n^2+4mn-(s^2+4ms)+2s(n-s)\right)\right).
    \end{equation*}

By Proposition \ref{Prop: Borel--Serre stratum}, we obtain a $\widetilde{\mathbf{T}}^S_{m+n}$-equivariant isomorphism
    \begin{equation*}
        H^i_{Q,(c)}\xrightarrow{\sim}
    \end{equation*}
    \begin{equation*}
        \bigoplus_{[g]\in Q_{S\setminus T}\setminus \widetilde{G}_{m+n,S\setminus T}/\widetilde{K}_{S\setminus T}}\mathcal{S}_Q^{\ast}\textnormal{Ind}_{Q_T}^{\widetilde{G}_T}\mathbf{R}^i\Gamma\left(K_{M,g}^T,R\Gamma\left(\overline{\mathfrak{X}}_M,(j_!)R\Gamma(K_{U,g}^T,\mathcal{V})\right)\right)_{\widetilde{\mathfrak{m}}}
    \end{equation*}
    where $K_{M,g}=\im\left(Q(\mathbf{A}_{F^+}^{\infty})\cap g\widetilde{K}g^{-1}\to M(\mathbf{A}_{F^+}^{\infty})\right)$, $K_{U,g}=U(\mathbf{A}_{F^+}^{\infty})\cap g\widetilde{K}g^{-1}$ and $\mathcal{S}_Q:\widetilde{\mathbf{T}}^S_{m+n}\to \mathbf{T}^S_{n_1}\otimes...\otimes \mathbf{T}^S_{n_h}\otimes \widetilde{\mathbf{T}}^S_{m+n_0}$ denotes the unnormalised Satake transform.

    Fix a double coset representative $g$ and set $K=K_{M,g}$, $\mathcal{V}_{U}=R\Gamma(K_{U,g}^T,\mathcal{V})$, and $\mathcal{V}^j_{U}=H^j(\mathcal{V}_{U})$. It suffices to study the range of non-vanishing degrees of
    \begin{equation*}
        H^i_{M,(c)}:=\mathcal{S}^{\ast}_{Q}\mathbf{R}^i\Gamma\left(K^T,R\Gamma(\overline{\mathfrak{X}}_M,(j_!)\mathcal{V}_{U})\right)_{\widetilde{\mathfrak{m}}}.
    \end{equation*}
    We have $\widetilde{\mathbf{T}}^S_{m+n}$-equivariant spectral sequences
    \begin{equation*}
        E_{2,(c)}^{i,j}=\varinjlim_{L_{T}\leq M(\mathcal{O}_{F^+,T})}H^i_{(c)}(X_{K^{T}L_{T}}^{M},\mathcal{V}_{U}^j)_{\widetilde{\mathfrak{m}}}\Rightarrow H^{i+j}_{M,(c)}
    \end{equation*}
    and, as the induced filtrations have length bounded in terms of $n$, $m$ and $F$, we are further led to study the non-vanishing range of the $E_2$-page.
    
     After possibly shrinking $K^T$, we can assume that for a cofinal system of compact open subgroups $L_T$ we have a decomposition
    \begin{equation}\label{Eq: decomposed subgroup}
        K^TL_T=K_{1}\times...\times K_{h}\times \widetilde{K}\leq G_{n_1}(\widehat{\mathcal{O}}_{F^+})\times...\times G_{n_h}(\widehat{\mathcal{O}}_{F^+})\times \widetilde{G}_{m+n_0}(\widehat{\mathcal{O}}_{F^+}).
    \end{equation}
    Indeed, by an application of the Hochschild--Serre spectral sequence, we see that the range of non-vanishing degrees at level $K^TL_T$ and at a normal subgroup $K'$ agree up to $[K^TL_T:K'] $-torsion. Moreover, the index of the normal subgroup can be chosen to only depend on $\widetilde{K}_{S\setminus T}$.
    
    We claim that there exist integers $N_{Q,3}\geq 0$ only depending on $m,n$ and $F$, and $N_{Q,4}\geq 0$ only depending on $\widetilde{\lambda}^T$ such that, for any integer $j\geq 0$, $\widetilde{H}^i_{(c)}(K^T,\mathcal{V}_{U}^j)_{\widetilde{\mathfrak{m}}}$ is killed by $p^{N_{Q,4}}\Delta_q^{N_{Q,3}}$ for
    \begin{equation*}
        i> (\sum_{1\leq l\leq h}d_{n_l})-1+ \max\Big(d_{m+n_0},
    \end{equation*}
    \begin{equation*}
        \max_{n_0\geq s\geq 0}\left(d_{m+s}+d_{n_0-s}-1+\Sigma^{T}\left(n^2_0+4mn_0-(s^2+4ms)+2s(n_0-s)\right)\right)\Big).
    \end{equation*}
    
    Note that, for any $L_T$ as in \eqref{Eq: decomposed subgroup}, after possibly enlarging $\mathcal{O}$, using that $m\geq n$ and that $\widetilde{\mathfrak{n}}$ is non-Eisenstein, we have that any maximal ideal of $\mathbf{T}^S_{n_1}\otimes_{\mathcal{O}}\cdots\otimes_{\mathcal{O}}\mathbf{T}_{n_h}^S\otimes_{\mathcal{O}}\widetilde{\mathbf{T}}^S_{m+n_0}$ supported on $H^{\ast}_{(c)}(X^M_{K^TL_T},\mathcal{V}^{\ast}_U)_{\widetilde{\mathfrak{m}}}$ that pulls back to $\widetilde{\mathfrak{m}}$ along the unnormalised Satake transform is of the form $\left(\mathfrak{m}_1,\cdots,\mathfrak{m}_h,\mathcal{S}_{m}^{\ast}(\mathfrak{m}_0,\widetilde{\mathfrak{n}})\right)$ for maximal ideals $\mathfrak{m}_l\leq \mathbf{T}_{n_l}^S$, $0\leq l\leq h$, of Galois type. As the maximal ideals in the support of $\widetilde{H}^{\ast}_{(c)}(K^T,\mathcal{V}^{\ast}_U)$ are in bijection with maximal ideals in the support of $H^{\ast}_{(c)}(X^M_{K^TL_T},\mathcal{V}^{\ast}_U)_{\widetilde{\mathfrak{m}}}$ for any pro-$p$ compact open subgroup $L_T$ (see eg. the proof of \cite[Lemma 2.1.14]{GN20}), it further suffices to study the vanishing range after localisation at a fixed such maximal ideal $\left(\mathfrak{m}_1,\cdots,\mathfrak{m}_h,\mathcal{S}_{m}^{\ast}(\mathfrak{m}_0,\widetilde{\mathfrak{n}})\right)$ pulling back to $\widetilde{\mathfrak{m}}$.
    
    Moreover, by Kostant's formula and finiteness of continuous group cohomology of a profinite group (see the proof of \cite[Lemma 4.4.6]{Aca25}), for every $j\geq 0$, there exist maps
    \begin{equation*}
        \mathcal{V}_{U,(c)}^j\xrightarrow{\alpha} \mathcal{L}\xrightarrow{\beta}\mathcal{V}_{U,(c)}^j
    \end{equation*}
    of $\mathcal{O}/\varpi^k[K]$-modules such that $\alpha\circ \beta=\beta\circ \alpha=p^{N_Q}$
    where $\mathcal{L}$ is the direct sum of modules of the form $\mathcal{V}_{\lambda_1^T}/\varpi^k\otimes...\otimes\mathcal{V}_{\lambda_h^T}/\varpi^k\otimes \mathcal{V}_{\widetilde{\mu}^T}/\varpi^k$ associated with highest weights for the groups $G_{n_1},...,G_{n_h},\widetilde{G}_{m+n_0}$ and the exponent $N_Q$ depends solely on $\widetilde{\lambda}^T$. In particular, it suffices to study the range of non-vanishing degrees for $\widetilde{H}^i_{(c)}(K^T,\mathcal{L})_{\left(\mathfrak{m}_1,...,\mathfrak{m}_h,\mathcal{S}_m^{\ast}(\mathfrak{m}_0,\widetilde{\mathfrak{n}})\right)}$.
    
    Write $\widetilde{K}^T=K^T\cap \widetilde{G}_{m+n_0}(\mathbf{A}_{F^+}^{\infty})$ and note that, by Theorem \ref{Th: Delta torsion vanishing}, if $T\in \widetilde{\mathbf{T}}^S_{m+n_0}$ kills $\widetilde{H}^i_{\partial}(\widetilde{K}^T,\mathcal{V}_{\widetilde{\mu}}/\varpi^k)_{\mathcal{S}_m^{\ast}(\mathfrak{m}_0,\widetilde{\mathfrak{n}})}$, then $\Delta_{m+n_0,q}T$ kills $\widetilde{H}^{i}_{(c)}(\widetilde{K}^T,\mathcal{V}_{\widetilde{\mu}}/\varpi^k)_{\mathcal{S}_m^{\ast}(\mathfrak{m}_0,\widetilde{\mathfrak{n}})}$.
    In particular, by the K\"unneth formula applied to $\widetilde{H}^i_{(c)}(K^T,\mathcal{L})_{\left(\mathfrak{m}_1,...,\mathfrak{m}_h,\mathcal{S}_m^{\ast}(\mathfrak{m}_0,\widetilde{\mathfrak{n}})\right)}$ 
    combined with the induction hypothesis, Theorem \ref{Th: Delta torsion vanishing} (iii) and the fact that the top cohomological degree for $G_{n_l}$ is $d_{n_l}-1$, we obtain the claim.
    
Finally, by a theorem of Lazard \cite[Chap. V. Thm 2.2.8]{Lazard1965} and Serre \cite{serre1965dimension}, $\mathcal{V}^j_{U,(c)}$ vanishes for $j$ above 
    \begin{equation*}
        \Sigma^T\left(n^2+4mn-(n_0^2+4mn_0)+\sum_{0\leq l_1\neq l_2 \leq h }n_{l_1}n_{l_2}\right),
    \end{equation*}
    the dimension of $\prod_{\Bar{v}\in  S_p(F^+)\setminus T}U(\mathcal{O}_{F^+_{\overline{v}}})$ as a $p$-adic manifold. Therefore, the following computation for $0\leq s\leq n_0$ concludes the proof of (i)
    \begin{equation*}
        (\sum_{1\leq l\leq h}d_{n_l})+d_{m+s}+d_{n_0-s}+\Sigma^{T}\left(n^2_0+4mn_0-(s^2+4ms)+2s(n_0-s)\right)+
    \end{equation*}
    \begin{equation*}
        \Sigma^T\left(n^2+4mn-(4mn_0+n_0^2)+\sum_{0\leq l_1\neq l_2 \leq h }n_{l_1}n_{l_2}\right)=
    \end{equation*}
    \begin{equation*}
        \left((\sum_{1\leq l\leq h}d_{n_l})+\Sigma^T\left(\sum_{1\leq l_1\neq l_2\leq h}n_{l_1}n_{l_2}\right)\right)+d_{n_0-s}+d_{m+s}+
    \end{equation*}
    \begin{equation*}
        \Sigma^T\bigg(n^2+4mn-(s^2+4ms)+2s(n_0-s)+2n_0(n-n_0)\bigg)\leq 
    \end{equation*}
    \begin{equation*}
        \bigg(d_{n-n_0}+d_{n_0-s}+ [F^+:\mathbf{Q}]\big(2s(n_0-s)+2n_0(n-n_0)-2s(n-s)\big)\bigg)+d_{m+s}+
    \end{equation*}
    \begin{equation*}
        \Sigma^T\bigg(n^2+4mn-(s^2+4ms)+2s(n-s)\bigg)=
    \end{equation*}
    \begin{equation*}
        d_{n-s}+d_{m+s}+\Sigma^T\bigg(n^2+4mn-(s^2+4ms)+2s(n-s)\bigg).
    \end{equation*}

    We now explain the modifications to the proof needed to prove (ii). As in the case of (i), in the induction step one can reduce the problem to studying the range of non-vanishing degrees of $\widetilde{H}^i_{(c)}(K^T,\mathcal{V}^j_U)_{\widetilde{\mathfrak{m}}}$. By Frobenius reciprocity, writing $\mathcal{W}^j=\textnormal{c-Ind}_{K^T}^{M(\widehat{\mathcal{O}}_{F^+}^T)}\mathcal{V}_U^j$, we can instead study $\widetilde{H}^i_{(c)}(M(\widehat{\mathcal{O}}_{F^+}^T),\mathcal{W}^j)_{\widetilde{\mathfrak{m}}}$. By possibly enlarging $\mathcal{O}$ and taking a Jordan--H\"older series, we can further reduce to the case of $\widetilde{H}^i_{(c)}(M(\widehat{\mathcal{O}}_{F^+}^T),\mathcal{W})_{\widetilde{\mathfrak{m}}}$ for $\mathcal{W}$ an absolutely irreducible $k[M(\mathcal{O}_{F^+,S\setminus T})]$-module for which we can apply K\"unneth to conclude via induction.
\end{proof}
\begin{Rem}
    A weaker non-trivial upper bound similar to Lemma \ref{lem_keylemma} (i) of the form $\max_{0\leq n_0< n}(d_{m+n_0}+ d_{n-n_0} + \Sigma^T4(m+n)^2)$ can be achieved without any use of $\Delta_q$, using that, by known cases of the Calegari--Emerton conjecture \cite{HansenJohansson2023}, completed cohomology of $\widetilde{G}_m$ vanishes above middle degree. This bound would suffice for our characteristic $0$ applications, but would be conceptually unsatisfying, as the bounds of Lemma \ref{lem_keylemma} (ii) later recover the conditions on $F^+$ present in many previous integral local-global compatibility results.
\end{Rem}

We now note that since the Hecke operator $\Delta_q: \wt{H}_{(c)}^i(\wt{K}^T, \mc{V}_{\wt{\lambda}^T}) \to \wt{H}_{(c)}^i(\wt{K}^T, \mc{V}_{\wt{\lambda}^T})$ is $\wt{G}_{m+n, T}$-equivariant and partially completed cohomology is $\varpi$-adically admissible, this map is automatically strict, and thus has closed image. We define 
 \begin{equation*}
     \wt{H}_{(c)}^i(\wt{K}^T, \mc{V}_{\wt{\lambda}^T})[1/\Delta_q]:= \varinjlim_{\times \Delta_q}\wt{H}_{(c)}^i(\wt{K}^T, \mc{V}_{\wt{\lambda}^T}),
 \end{equation*}
 topologized via the inductive limit topology. After inverting $p$, it is naturally an LB-space, but we do not claim it is a strict LB-space. Note however, by the descending chain condition, for $N\gg 0$ we have $\Delta_q^N \wt{H}_{(c)}^i(\wt{K}^T, \mc{V}_{\wt{\lambda}^T}) = \Delta_q^{N + j}\wt{H}_{(c)}^i(\wt{K}^T, \mc{V}_{\wt{\lambda}^T})$ for any $j \ge 0$.

 We arrive at the main theorem of the subsection.
\begin{Th}\label{Th: key theorem on middle degree coh}
    Assume that $\Sigma^T/[F^+:\mathbf{Q}]<1/2$ and let $q$ be a rational prime, completely split in $F$ satisfying $S_q(F^+)\cap S=\emptyset$. Then, for any sufficiently large integer $m\geq 1$, the following are satisfied for any maximal ideal $\widetilde{\mathfrak{m}}\leq \widetilde{\mathbf{T}}_{m+n}^S$ as in Lemma \ref{lem_keylemma}, $S$-good subgroup $\widetilde{K}\leq \widetilde{G}_{m+n}(\mathbf{A}_{F^+}^{\infty})$ and weight $\widetilde{\lambda}\in (\mathbf{Z}^{2(m+n)}_+)^{\widetilde{I}_p}$.

    There exist integers $N_1\geq 0$, only depending on $m$, and $F$, and $N_2\geq 0$, only depending on $\widetilde{\lambda}^T$ and $\widetilde{K}^T$, such that the following hold.

    \begin{enumerate}
        \item In the case of decomposed generic $\widetilde{\mathfrak{m}}$, $\widetilde{H}^{d_{m+n}}(\widetilde{K}^T,\mathcal{V}_{\widetilde{\lambda}})_{\widetilde{\mathfrak{m}}}$, and, in general, $\widetilde{H}^{d_{m+n}}(\widetilde{K}^T,\mathcal{V}_{\widetilde{\lambda}})_{\widetilde{\mathfrak{m}}}[1/\Delta_q]$ is $p$-torsion free.
        \item The natural map
        \begin{equation*}
            \widetilde{H}^{d_{m+n}}_{c}(\widetilde{K}^{T},\mathcal{V}_{\widetilde{\lambda}})_{\widetilde{\mathfrak{m}}}\to\widetilde{H}^{d_{m+n}}(\widetilde{K}^{T},\mathcal{V}_{\widetilde{\lambda}})_{\widetilde{\mathfrak{m}}}
        \end{equation*}
        has kernel and cokernel killed by $p^{N_2}\Delta_q^{N_1}$. If $\widetilde{\mathfrak{m}}$ is decomposed generic, we can choose $N_1$ and $N_2$ to be zero.
        \item There exist integers $N_1,N_2\geq 0$ such that, for $i\neq d_{m+n}$, the cohomology group
        \begin{equation*}
        \widetilde{H}^i(\widetilde{K}^T,\mathcal{V}_{\widetilde{\lambda}})_{\widetilde{\mathfrak{m}}}
        \end{equation*}
        is killed by $p^{N_2}\Delta_q^{N_1}$ and in fact vanishes if $\widetilde{\mathfrak{m}}$ is decomposed generic. 
        \item The $E$-linear LB-representation \begin{equation*}
           \widetilde{H}^{d_{m+n}}(\widetilde{K}^T,\mathcal{V}_{\widetilde{\lambda}^T})_{\widetilde{\mathfrak{m}}}[1/p, 1/\Delta_q]
        \end{equation*}
        of $\widetilde{G}_{m+n,T}$ has a dense set of locally $V_{\widetilde{\lambda}_T}^{\vee}$-algebraic vectors. If $\widetilde{\mathfrak{m}}$ is decomposed generic, the claim holds before localising at $\Delta_q$.
    \end{enumerate}
\end{Th}
\begin{proof}
The first claim is a direct consequence of Theorems \ref{th_CSvanishing} and \ref{Th: Delta torsion vanishing}, respectively.

    We claim that if $\Sigma^T/[F^+:\mathbf{Q}]<1/2$ then for any sufficiently large $m\geq n$ and any $0 \le n_0 < n$ we have\footnote{Setting $c = \Sigma^T/[F^+:\mathbf{Q}]$, we can take any $m > \frac{1}{2}\cdot \frac{(n + 3n_0)c - 2n_0}{1-2c}$.}
    \begin{equation}\label{eq_middledegeineq}
        d_{m+n_0}+d_{n- n_0} - 1+(4mn - 4mn_0 + 2nn_0 + n^2 - 3n_0^2)\Sigma^T<d_{m+n}-1.
    \end{equation}
    Indeed, combining like terms and factoring out factors of $(n-n_0) > 0$ and dividing out by strictly positive quantities yields an inequality of the form 
    \begin{equation}
    \label{eq: inequality for large enough m}
    \frac{\Sigma^T}{[F^+:\Q]} < \frac{1}{2}\cdot\frac{m + n_0}{m + \frac{1}{4}(n + 3n_0)}.
    \end{equation}
    Since we assumed the strict inequality $\frac{\Sigma^T}{[F^+:\Q]} < 1/2$ and clearly $\lim_{m \to \infty} \frac{m + n_0}{m + \frac{1}{4}(n + 3n_0)} = 1$, for $m$ sufficiently large we have $\frac{\Sigma^T}{[F^+:\Q]} < \frac{1}{2}\cdot \frac{m + n_0}{m + \frac{1}{4}(n + 3n_0)}$, implying the original inequality. Thus, applying Lemma \ref{lem_keylemma}(i) implies that $\wt{H}_{\partial}^i(\wt{K}^T, \mc{V}_{\wt{\lambda}^T})_{\wt{\mf{m}}}$ is killed by some $p^{N_2}\Delta_q^{N_1}$ for all $i \ge d_{m+n} - 1$. In particular, taking the excision long exact sequence on cohomology, we see that (ii) follows from Lemma \ref{lem_keylemma}. 

    By Theorem \ref{Th: Delta torsion vanishing}, we see that $\widetilde{H}^i(\widetilde{K}^T,\mathcal{V}_{\widetilde{\lambda}^T})_{\widetilde{\mathfrak{m}}}$ is killed by $\Delta_q$ below the middle degree $d_{m+n}$ and that the map $\widetilde{H}^i(\widetilde{K}^T,\mathcal{V}_{\widetilde{\lambda}^T})_{\widetilde{\mathfrak{m}}}\xrightarrow{ }\widetilde{H}^i_{\partial}(\widetilde{K}^T,\mathcal{V}_{\widetilde{\lambda}^T})_{\widetilde{\mathfrak{m}}}$ has kernel and cokernel killed by $\Delta_q$ for $i>d_{m+n}$. In particular, (iii) follows from Lemma \ref{lem_keylemma} and \eqref{eq_middledegeineq}.

    As the proof of (iv) is simpler in the case of decomposed generic $\widetilde{\mathfrak{m}}$, we only consider the general case. Note that we have a $\widetilde{\mathbf{T}}^S_{m+n}$-equivariant short exact sequence
    \begin{equation*}
        0\to \widehat{H}^{d_{m+n}}_c(\widetilde{K}^T,\mathcal{V}_{\widetilde{\lambda}})_{\widetilde{\mathfrak{m}}}\to \widetilde{H}^{d_{m+n}}_c(\widetilde{K}^T,\mathcal{V}_{\widetilde{\lambda}})_{\widetilde{\mathfrak{m}}}\to T_pH^{d_{m+n}+1}_c(\widetilde{K}^T,\mathcal{V}_{\widetilde{\lambda}})_{\widetilde{\mathfrak{m}}}\to 0
    \end{equation*}
    of $\varpi$-adically admissible representations of $\widetilde{G}_T$ where, on the LHS, we have the $p$-adic completion of
    \begin{equation*}
        \varinjlim_{ \widetilde{K}_T\leq \widetilde{G}_{m+n,T}}H^{d_{m+n}}_c(X^{\widetilde{G}_{m+n}}_{\widetilde{K}^T\widetilde{K}_T},\mathcal{V}_{\widetilde{\lambda}})_{\widetilde{\mathfrak{m}}},
    \end{equation*}
    and, on the RHS, we have the $p$-adic Tate module
    \begin{equation*}
        \varprojlim_{s}\left(\varinjlim_{\widetilde{K}_T\leq \widetilde{G}_{m+n,T}}H^{d_{m+n}+1}_c(X^{\widetilde{G}_{m+n}}_{\widetilde{K}^T\widetilde{K}_T},\mathcal{V}_{\widetilde{\lambda}})_{\widetilde{\mathfrak{m}}}[p^s]\right).
    \end{equation*}

    In particular, invoking Theorem \ref{Th: Delta torsion vanishing} and (ii), we obtain that the natural map
    \begin{equation*}
\widehat{H}^{d_{m+n}}_c(\widetilde{K}^T,\mathcal{V}_{\widetilde{\lambda}})_{\widetilde{\mathfrak{m}}}[1/p,1/\Delta_q]\xrightarrow{} \widetilde{H}^{d_{m+n}}(\widetilde{K}^T,\mathcal{V}_{\widetilde{\lambda}})_{\widetilde{\mathfrak{m}}}[1/p,1/\Delta_q]
    \end{equation*} 
    is an isomorphism. Therefore, smooth vectors are dense in the latter.
    Indeed, for any $E$-linear LB-space $V = \varinjlim_i V_i$ for $V_i$ an $E$-Banach space and compatible dense subsets $X_i \subset V_i$, $\varinjlim_i X_i$ is dense in $V$. More generally, by the descending chain condition for admissible Banach representations, this argument shows that for $N \gg 0$, the natural map $\Delta_q^N\widehat{H}^{d_{m+n}}_c(\widetilde{K}^T,\mathcal{V}_{\widetilde{\lambda}})_{\widetilde{\mathfrak{m}}}[1/p]\xrightarrow{} \Delta_q^N\widetilde{H}^{d_{m+n}}(\widetilde{K}^T,\mathcal{V}_{\widetilde{\lambda}})_{\widetilde{\mathfrak{m}}}[1/p]$ is surjective, and thus $\Delta_q^N\widetilde{H}^{d_{m+n}}(\widetilde{K}^T,\mathcal{V}_{\widetilde{\lambda}})_{\widetilde{\mathfrak{m}}}[1/p]$ admits a topological, Hecke-equivariant surjection from $\widehat{H}^{d_{m+n}}_c(\widetilde{K}^T,\mathcal{V}_{\widetilde{\lambda}})_{\widetilde{\mathfrak{m}}}[1/p]$, inside which smooth vectors are dense.
    
    Finally, by \cite[Theorem 2.2.17]{Em06}, we have an isomorphism
    \begin{equation*}
        \widetilde{H}^{d_{m+n}}(\widetilde{K}^T,\mathcal{V}_{\widetilde{\lambda}})_{\widetilde{\mathfrak{m}}}[1/p]\cong \left(\widetilde{H}^{d_{m+n}}(\widetilde{K}^T,\mathcal{V}_{\widetilde{\lambda}^T})_{\widetilde{\mathfrak{m}}}[1/p]\right)\otimes_E V_{\widetilde{\lambda}_T}
    \end{equation*}
    of Banach $E$-representations of $\widetilde{G}_{m+n,T}$.
\end{proof}

\subsection{Pseudodeformation rings}
We collect the local and global pseudodeformation rings required for our arguments. Let $E\leq \overline{\mathbf{Q}}_p$ be a subfield, finite over $\mathbf{Q}_p$, and denote by $\mathcal{O}$ its ring of integers and by $k$ its residue field.

\subsubsection{Local semi-stable pseudodeformation rings}
Let $K/\mathbf{Q}_p$ be a finite extension, and assume that $E$ is so that $|\Hom(K,E)|=[K:\mathbf{Q}_p].$
Let $\overline{D}:G_K\to k$ be a continuous $m$-dimensional determinant in the sense of \cite{Che14}. Denote by $R_{\overline{D}}$ the pseudodeformation ring introduced in \cite{Che14} and note that it is a complete Noetherian $\mathcal{O}$-algebra. We need the following special case of \cite[Theorem 3.3.6]{Aca25}.
\begin{Th}\label{Th: de rham defn rings}
    Given $\lambda \in (\mathbf{Z}_+^m)^{\Hom(K,E)}$, there exists a reduced $p$-torsion free quotient
    \begin{equation*}
        R_{\overline{D}}\to R_{\overline{D}}^{\textnormal{st},\lambda}
    \end{equation*}
    characterised by the following property.
    \begin{itemize}
        \item Let $x:R_{\overline{D}}\to \overline{\mathbf{Q}}_p$ be an $\mathcal{O}$-algebra homomorphism and $\rho_x:G_K\to \textnormal{GL}_m(\overline{\mathbf{Q}}_p)$ be the corresponding semi-simple Galois representation. Then $x$ factors through $R^{\textnormal{st},\lambda}_{\overline{D}}$ if and only if $\rho_x$ is semi-stable with $\tau$-labelled Hodge--Tate weights
        \begin{equation*}
            \lambda_{\tau,1}+m-1>...>\lambda_{\tau,m}.
        \end{equation*}
    \end{itemize}
\end{Th}

\subsubsection{Global semi-stable pseudodeformation rings}
Returning to the global setup of \S\ref{Section: locally symmetric spaces}, we consider a continuous $m$-dimensional determinant $\overline{D}:G_{F,S}\to k$. 
\begin{Th}\label{Th: torsion semistable defn rings}
\begin{enumerate}
    \item \textnormal{(Wake--Wang-Erickson)} Given integers $a\leq b$, there exists a quotient $R_{\overline{D}}\to R_{\overline{D}}^{T\textnormal{-st},[a,b]} $ characterised by the following property.
    \begin{itemize}
        \item Given an Artinian local $\mathcal{O}$-algebra $A$ with residue field $k$. A point $x: R_{\overline{D}}\to A$ factors through $R_{\overline{D}}^{T\textnormal{-st},[a,b]}$ if and only if there is a Cayley--Hamilton representation $(\mathcal{E},\rho, D)$ lifting $D_x$ such that, for every $v\in T$, $\mathcal{E}$ lies in the category of torsion semistable $\mathbf{Z}_p[G_{K_v}]$-modules with Hodge--Tate weights lying in the range $[a,b]$.
    \end{itemize}
    In particular, $R_{\overline{D}}\to R_{\overline{D}}^{T\textnormal{-st},[a,b]} $ satisfies the following property.
    \begin{itemize}
        \item Let $x:R_{\overline{D}}\to \overline{\mathbf{Q}}_p$ be an $\mathcal{O}$-algebra homomorphism and $\rho_x:G_{F,S}\to \textnormal{GL}_m(\overline{\mathbf{Q}}_p)$ be the corresponding semi-simple Galois representation. Then $x$ factors through $R_{\overline{D}}^{T\textnormal{-st},[a,b]} $ if and only if, for every $v\in T$, $\rho_x|_{G_{K_v}}$ is semi-stable with Hodge--Tate weights in $[a,b]$.
    \end{itemize}
    \item Given $\lambda \in (\mathbf{Z}_+^m)^{\Hom(K,E)}$, there exists a quotient $R_{\overline{D}}\to R_{\overline{D}}^{\textnormal{st},\lambda_T}$ satisfying the following property.
    \begin{itemize}
        \item Let $x:R_{\overline{D}}\to \overline{\mathbf{Q}}_p$ be an $\mathcal{O}$-algebra homomorphism and $\rho_x:G_{F,S}\to \textnormal{GL}_m(\overline{\mathbf{Q}}_p)$ be the corresponding semi-simple Galois representation. Then $x$ factors through $R_{\overline{D}}^{\textnormal{st},\lambda_T}$ if and only if, for every $v\in T$, $\rho_x|_{G_{K_v}}$ is semi-stable with $\tau$-labelled Hodge--Tate weights
        \begin{equation*}
            \lambda_{\tau,1}+m-1>...>\lambda_{\tau,m}.
        \end{equation*}
    \end{itemize}
\end{enumerate}
    
\end{Th}
\begin{proof}
    The first claim follows from \cite[Theorem 2.5.5,\S5.2, Remark 5.2.3,\S5.3]{WWE19}, for integers $a=\min_{\tau}(\lambda_{\tau,n})<b=\max_{\tau}(\lambda_{\tau,1}+n-1)$.
    
    To prove the second assertion, let $R_{\textnormal{loc}}=\widehat{\otimes}_{\mathcal{O},v\in T}R_{\overline{D}|_{G_{F_v}}}$ and consider the quotient $R_{\textnormal{loc}}\to R_{\textnormal{loc}}^{\textnormal{st},\lambda_T}:=\widehat{\otimes}_{\mathcal{O},v\in T}R_{\overline{D}|_{G_{F_v}}}^{\textnormal{st},\lambda_v}$ provided by Theorem \ref{Th: de rham defn rings}. We then take
    \begin{equation*}
        R_{\overline{D}}^{\textnormal{st},\lambda_T}=R_{\overline{D}}^{T\textnormal{-st},[a,b]}\widehat{\otimes}_{R_{\textnormal{loc}}}R_{\textnormal{loc}}^{\textnormal{st},\lambda_T}
    \end{equation*}
    and note that a $\overline{\mathbf{Q}}_p$-point $x$ factors through this quotient if and only if, for every $v\in T$, $\rho_x|_{G_{F_v}}$ is semi-stable with semi-simplification $(\rho_x|_{G_{F_v}})^{\textnormal{ss}}$ of the desired $\tau$-labelled Hodge--Tate weights. This does the job as Fontaine's functor $D_{\textnormal{HT}}$ is exact.
\end{proof}

\section{Applications to local-global compatibility}
Recall that we have fixed an integer $n\geq 2$, a CM number field $F$ and a finite set $S$ of finite places of $F^+$ containing the $p$-adic places. Let $q$ denote a rational prime that splits completely in $F$
and satisfies $ S_q(F^+)\cap S=\emptyset$. Let $m\geq 1$ be an integer. Let $\wt{\mf{m}}\leq \wt{\T}^S_{m+n}$ be an automorphic maximal ideal of the Hecke algebra. Then note that by Theorem \ref{Th: Existence of group determinant for unitary group}, there is an action of $R_{\ol{D}_{\wt{\mf{m}}}}$ on $\wt{H}^{\ast}(\wt{K}^{T}, \mc{V}_{\wt{\lambda}^T})_{\wt{\mf{m}}}$ for any choice of $T \subset S_p(F^+)$, which controls the Galois representations appearing in partially completed cohomology. We first have the following local-global compatibility in middle degree.

\begin{Th}\label{Th: LGC for Gtilde}
    Consider an $S$-good subgroup $\widetilde{K}\leq \widetilde{G}_{m+n}(\mathbf{A}_{F^+}^{\infty})$, a subset $T\subset S_p(F^+)$, an automorphic maximal ideal $\widetilde{\mathfrak{m}}\leq \widetilde{\mathbf{T}}^S_{m+n}$, and a weight $\widetilde{\lambda}^T\in (\mathbf{Z}_+^{2(m+n)})^{\widetilde{I}^T}$. Assume that the following properties are satisfied.
    \begin{enumerate}
        \item The CM field $F$ satisfies Assumption \ref{ass_CMfieldassumption}.
        \item The set $S$ satisfies Assumption \ref{assn_setofbadprimes}.
        \item We have $\widetilde{K}_{\Bar{v}}=\widetilde{\textnormal{Iw}}_{\Bar{v}}$ for $\Bar{v}\in S_p(F^+)\setminus T$.
        \item The maximal ideal is of the form $\widetilde{\mathfrak{m}}=\mathcal{S}_m^{\ast}(\mathfrak{m},\widetilde{\mathfrak{n}})$ with $\widetilde{\mathfrak{n}}$ being a non-Eisenstein maximal ideal.
        \item We have $2\sum_{\Bar{v}\in S_p(F^+)\setminus T}[F^+_{\Bar{v}}:\mathbf{Q}_p]<[F^+:\mathbf{Q}]$.
        \item The integer $m\geq 1$ is large enough for Theorem \ref{Th: key theorem on middle degree coh} to apply with $F$ and $n$.
    \end{enumerate}
    Then the following statements hold.
    \begin{itemize}
        \item The action of $R_{\overline{D}_{\widetilde{\mathfrak{m}}}}$ on $\widetilde{H}^{d_{m+n}}(\widetilde{K}^{T},\mathcal{V}_{\widetilde{\lambda}^T})_{\widetilde{\mathfrak{m}}}[1/\Delta_q]$ factors through the quotient $R_{\overline{D}_{\widetilde{\mathfrak{m}}}}^{\textnormal{st},\widetilde{\lambda}^T}$ from Theorem \ref{Th: torsion semistable defn rings}.
        \item If $\widetilde{\mathfrak{m}}\leq \widetilde{\mathbf{T}}_{m+n}^S$ is decomposed generic, the action of $R_{\overline{D}_{\widetilde{\mathfrak{m}}}}$ on $\widetilde{H}^{d_{m+n}}(\widetilde{K}^{T},\mathcal{V}_{\widetilde{\lambda}^T})_{\widetilde{\mathfrak{m}}}$ factors through the quotient $R_{\overline{D}_{\widetilde{\mathfrak{m}}}}^{S_p(F^+)\setminus T\textnormal{-st},[-a,a]}$ from Theorem \ref{Th: torsion semistable defn rings} for some integer $a\geq 0$.
    \end{itemize}
\end{Th}
\begin{proof}
    This is an application of local-global compatibility for classical automorphic forms, and a density argument. We only prove the first assertion, the other one having a similar proof.
    
    Namely, let $I_{\widetilde{\lambda}^T} = \ker(R_{\ol{D}_{\wt{\mf{m}}}} \to R_{\ol{D}_{\wt{\mf{m}}}}^{\textnormal{st}, \widetilde{\lambda}^T})$. It suffices to show $I_{\widetilde{\lambda}^T}$ acts by $0$ on $\wt{H}^{d_{m+n}}(\wt{K}^T, \mc{V}_{\wt{\lambda}^T})_{\wt{\mf{m}}}[1/\Delta_q]$. This module is $\mc{O}$-torsion-free by Theorem \ref{Th: key theorem on middle degree coh} (i), so we can work with the topological vector space $\wt{H}^{d_{m+n}}(\wt{K}^T, \mc{V}_{\wt{\lambda}^T})_{\wt{\mf{m}}}[1/p, 1/\Delta_q]$. Since the action of $R_{\ol{D}_{\wt{\mf{m}}}}$ is continuous, it is tempting to argue by density, but we do not know that $\wt{H}^{d_{m+n}}(\wt{K}^T, \mc{V}_{\wt{\lambda}^T})_{\wt{\mf{m}}}[1/p, 1/\Delta_q]$ is Hausdorff! Thus, instead we show the stronger statement that $I_{\widetilde{\lambda}^T}$ annihilates $\Delta_q^N\wt{H}^{d_{m+n}}(\wt{K}^T, \mc{V}_{\wt{\lambda}^T})_{\wt{\mf{m}}}[1/p]$ for $N \gg 0$.

    By the proof of Theorem \ref{Th: key theorem on middle degree coh} (iv), the image of the $\wt{\T}^S _{m+n}$-equivariant map $\wh{H}_c^{d_{m+n}}(\wt{K}^T, \mc{V}_{\wt{\lambda}^T})_{\wt{\mf{m}}}[1/p] \to \wt{H}^{d_{m+n}}(\wt{K}^T, \mc{V}_{\wt{\lambda}^T})_{\wt{\mf{m}}}[1/p]$ contains $\Delta_q^N\wt{H}^{d_{m+n}}(\wt{K}^T, \mc{V}_{\wt{\lambda}^T})_{\wt{\mf{m}}}[1/p]$. The first cohomology group mentioned is by definition the $p$-adic completion of 
    \begin{equation*}
        \varinjlim_{ \widetilde{K}_T\leq \widetilde{G}_{m+n,T}}H^{d_{m+n}}_c(X^{\widetilde{G}_{m+n}}_{\widetilde{K}^T\widetilde{K}_T},\mathcal{V}_{\widetilde{\lambda}})_{\widetilde{\mathfrak{m}}}[1/p],
    \end{equation*} where we have implicitly chosen $\wt{\lambda}_T \in (\mathbf{Z}_+^{2(m+n)})^{\widetilde{I}_T}$ such that the concatenation $\wt{\lambda} = (\widetilde{\lambda}^T,\widetilde{\lambda}_T)$ is cohomologically cuspidal in the sense of \cite[Definition 5.4.10]{Aca25}. Such a weight $\wt{\lambda}_T$ always exists by \cite[Lemma 5.4.11]{Aca25} and we pick one.
    
Since the weight is cohomologically cuspidal, it suffices to show $I_{\widetilde{\lambda}^T}$ annihilates $H^{d_{m+n}}(X^{\widetilde{G}_{m+n}}_{\wt{K}^T\wt{K}_T}, \mc{V}_{\wt{\lambda}})_{\widetilde{\mathfrak{m}}}[1/p]$. But this is an immediate consequence of the local-global compatibility result in Theorem \ref{Th: automorphic Galois representations for the unitary group}, where $a = \max(\pm\wt{\lambda}_{\tau, 2(m+n)}, \pm(\wt{\lambda}_{\tau, 1} + 2m + 2n - 1)) $.
Thus, $I_{\widetilde{\lambda}^T}$ annihilates $\wh{H}_c^{d_{m+n}}(\wt{K}^T, \mc{V}_{\wt{\lambda}})_{\wt{\mf{m}}}[1/p]$, and thus annihilates the subspace $\Delta_q^N\wt{H}^{d_{m+n}}(\wt{K}^T, \mc{V}_{\wt{\lambda}^T})_{\wt{\mf{m}}}[1/p]$ for any $N \gg 0$. The statement on $\wt{H}^{d_{m+n}}(\wt{K}^T, \mc{V}_{\wt{\lambda}^T})_{\wt{\mf{m}}}[1/p,1/\Delta_q]$ then follows.

\end{proof}

\begin{Prop}\label{Prop: LGC for Gtilde finite level}
    Consider an $S$-good subgroup $\widetilde{K}\leq \widetilde{G}_{m+n}(\mathbf{A}_{F+}^{\infty})$, an automorphic maximal ideal $\widetilde{\mathfrak{m}}\leq \widetilde{\mathbf{T}}^S_{m+n}$, a $p$-adic place $\Bar{v}$ of $F^+$, and a weight $\widetilde{\lambda}\in (\mathbf{Z}_+^{2(m+n)})^{\widetilde{I}_p}$. Assume that the following properties are satisfied.
    \begin{enumerate}
        \item The CM field $F$ satisfies Assumption \ref{ass_CMfieldassumption}.
        \item The set $S$ satisfies Assumption \ref{assn_setofbadprimes}.
        \item We have $\widetilde{K}_{\Bar{v}}=\widetilde{\textnormal{Iw}}_{\Bar{v}}$.
        \item The maximal ideal is of the form $\widetilde{\mathfrak{m}}=\mathcal{S}_m^{\ast}(\mathfrak{m},\widetilde{\mathfrak{n}})$ with $\widetilde{\mathfrak{n}}$ being a non-Eisenstein maximal ideal.
        \item We have $2[F^+_{\Bar{v}}:\mathbf{Q}_p]<[F^+:\mathbf{Q}]$.
        \item The integer $m\geq 1$ is large enough for Theorem \ref{Th: key theorem on middle degree coh} to apply with $F$ and $n$.
        \end{enumerate}
        Then the following hold true.
        \begin{itemize}
            \item For any integer $i\geq 0$, there is a continuous determinant
    \begin{equation*}
        D_{\widetilde{\mathfrak{m}},(c)}:G_{F,S}\to \widetilde{\mathbf{T}}^S_{m+n}\left(H^{i}_{(c)}(X_{\widetilde{K}}^{\widetilde{G}_{m+n}},\mathcal{V}_{\widetilde{\lambda}})\right)_{\widetilde{\mathfrak{m}}}[1/p, 1/\Delta_q]
    \end{equation*}
    with $D_{\widetilde{\mathfrak{m}},(c)}(X-\textnormal{Frob}_w)=\widetilde{P}_{m+n,w}(X)$ for $w$ not lying above $S$ and such that the induced action of $R_{\overline{D}_{\widetilde{\mathfrak{m}},(c)}}$ on $H^{i}_{(c)}(X_{\widetilde{K}}^{\widetilde{G}_{m+n}},\mathcal{V}_{\widetilde{\lambda}})_{\widetilde{\mathfrak{m}}}[1/p, 1/\Delta_q]$ factors through $R_{\overline{D}_{\widetilde{\mathfrak{m}},(c)}}^{\textnormal{st},\widetilde{\lambda}_{\overline{v}}}$.
    \item If $\widetilde{\mathfrak{m}}$ is decomposed generic, there exists a continuous determinant
    \begin{equation*}
        D_{\widetilde{\mathfrak{m}},(c)}:G_{F,S}\to \widetilde{\mathbf{T}}_{m+n}^S\left(R\Gamma_{(c)}(X_{\widetilde{K}}^{\widetilde{G}_{m+n}},\mathcal{V}_{\widetilde{\lambda}})\right)_{\widetilde{\mathfrak{m}}}
    \end{equation*}
    with $D_{\widetilde{\mathfrak{m}},(c)}(X-\textnormal{Frob}_w)=\widetilde{P}_{m+n,w}(X)$ for $w$ not lying above $S$ and such that the induced action of $R_{\overline{D}_{\widetilde{\mathfrak{m}},(c)}}$ on $R\Gamma_{(c)}(X_{\widetilde{K}}^{\widetilde{G}_{m+n}},\mathcal{V}_{\widetilde{\lambda}})_{\widetilde{\mathfrak{m}}}$ factors through $R_{\overline{D}_{\widetilde{\mathfrak{m}}}}^{\{\Bar{v}\}\textnormal{-st},[-a,a]}$ for some integer $a\geq 1$.
        \end{itemize}
\end{Prop}
\begin{proof}
    We only prove the assertion in the case of decomposed generic $\widetilde{\mathfrak{m}}$. The more general but weaker case is proved by instead writing cohomology at finite level as higher locally algebraic vectors of partially completed middle degree cohomology via Emerton's spectral sequence.
    
    We first treat cohomology without compact support by applying Theorem \ref{Th: LGC for Gtilde} with $\widetilde{K}$, $T=S_p(F^+)\setminus\{\Bar{v}\}$, $\widetilde{\mathfrak{m}}\leq \widetilde{\mathbf{T}}^S_{m+n}$ and $\widetilde{\lambda}^T=\widetilde{\lambda}_{\Bar{v}}$. Note that, by Theorem \ref{Th: key theorem on middle degree coh}, the natural map
    \begin{equation*}
        \widetilde{H}^{d_{m+n}}(\widetilde{K}^T,\mathcal{V}_{\widetilde{\lambda}_{\overline{v}}})_{\widetilde{\mathfrak{m}}}/\varpi^k\widetilde{H}^{d_{m+n}}(\widetilde{K}^T,\mathcal{V}_{\widetilde{\lambda}_{\overline{v}}})_{\widetilde{\mathfrak{m}}}\to\widetilde{H}^{d_{m+n}}(\widetilde{K}^T,\mathcal{V}_{\widetilde{\lambda}_{\overline{v}}}/\varpi^k)_{\widetilde{\mathfrak{m}}}
    \end{equation*}
    is an isomorphism and, therefore, we obtain an action of $R_{\overline{D}_{\widetilde{\mathfrak{m}}}}$ on the target that is supported on $R_{\overline{D}_{\widetilde{\mathfrak{m}}}}^{\{\Bar{v}\}\textnormal{-st},[-a,a]}$.

    Moreover, we have a $\widetilde{\mathbf{T}}^S_{m+n}$-equivariant isomorphism
    \begin{equation*}
        R\Gamma\left(\widetilde{K}^T,R\Gamma(\overline{\mathfrak{X}}_{\widetilde{G}_{m+n}},\mathcal{V}_{\widetilde{\lambda}_{\Bar{v}}}/\varpi^k)\right)_{\widetilde{\mathfrak{m}}}\cong \widetilde{H}^{d_{m+n}}(\widetilde{K}^T,\mathcal{V}_{\widetilde{\lambda}_{\overline{v}}}/\varpi^k)_{\widetilde{\mathfrak{m}}}[-d_{m+n}]
    \end{equation*}
    in $D^+_{\textnormal{sm}}(\widetilde{G}_{m+n,T},\mathcal{O}/\varpi^k)$ yielding a $\widetilde{\mathbf{T}}^S_{m+n}$-equivariant isomorphism
    \begin{equation*}
        R\Gamma\left(\widetilde{K}_T,\widetilde{H}^{d_{m+n}}(\widetilde{K}^T,\mathcal{V}_{\widetilde{\lambda}_{\overline{v}}}/\varpi^k)_{\widetilde{\mathfrak{m}}}\otimes_{\mathcal{O}/\varpi^k}\mathcal{V}_{\widetilde{\lambda}_T}/\varpi^k\right)\cong R\Gamma(X^{\widetilde{G}_{m+n}}_{\widetilde{K}},\mathcal{V}_{\widetilde{\lambda}}/\varpi^k)_{\widetilde{\mathfrak{m}}}[d_{m+n}].
    \end{equation*}
    In particular, we obtain a determinant valued in $\widetilde{\mathbf{T}}_{m+n}^S\left(R\Gamma(X_{\widetilde{K}}^{\widetilde{G}_{m+n}},\mathcal{V}_{\widetilde{\lambda}}/\varpi^k)\right)_{\widetilde{\mathfrak{m}}}$ with the required properties and we construct $D_{\widetilde{\mathfrak{m}}}$ by passing to the limit over $k\geq 1$.

    We deduce the case of compactly supported cohomology via Poincar\'e duality. Recall that, by e.g. \cite[Corollary 2.2.21]{ACC23}, the duality involution $\iota:\widetilde{\mathbf{T}}^S_{m+n}\to\widetilde{\mathbf{T}}^S_{m+n}$ descends to an isomorphism
    \begin{equation*}
        \overline{\iota}:\widetilde{\mathbf{T}}^S_{m+n}\left(R\Gamma(X^{\widetilde{G}_{m+n}}_{\widetilde{K}},\mathcal{V}_{\widetilde{\lambda}}^{\vee})_{\iota(\widetilde{\mathfrak{m}})}\right)\xrightarrow{\sim} \widetilde{\mathbf{T}}^S_{m+n}\left(R\Gamma_c(X^{\widetilde{G}_{m+n}}_{\widetilde{K}},\mathcal{V}_{\widetilde{\lambda}})_{\widetilde{\mathfrak{m}}}\right).
    \end{equation*}
    As $\mathcal{V}_{\widetilde{\lambda}}^{\vee}$ is an $\mathcal{O}$-lattice in $V_{-w_0\widetilde{\lambda}}$, we can set $\mathcal{V}_{-w_0\widetilde{\lambda}}:=\mathcal{V}_{\widetilde{\lambda}}^{\vee}$. Moreover, $\widetilde{\mathfrak{m}}^{\vee}=\iota(\widetilde{\mathfrak{m}})$ is decomposed generic and satisfies (iv), and, by what we already proved, we obtain $D_{\widetilde{\mathfrak{m}}^{\vee}}:G_{F,S}\to \widetilde{\mathbf{T}}_{m+n}^S\left(R\Gamma(X_{\widetilde{K}}^{\widetilde{G}_{m+n}},\mathcal{V}_{\widetilde{\lambda}}^{\vee})\right)_{\widetilde{\mathfrak{m}}^{\vee}}$ with $D_{\widetilde{\mathfrak{m}}^{\vee}}(X-\textnormal{Frob}_w)=\widetilde{P}_{m+n,w}(X)$, $w\notin S$, inducing $R_{\overline{D}_{\widetilde{\mathfrak{m}}^\vee}}^{\{\Bar{v}\}\textnormal{-st},[-a,a]}\to \widetilde{\mathbf{T}}_{m+n}^S\left(R\Gamma(X_{\widetilde{K}}^{\widetilde{G}_{m+n}},\mathcal{V}_{\widetilde{\lambda}}^{\vee})\right)_{\widetilde{\mathfrak{m}}^{\vee}}$. By definition, see \cite{WWE19}, this means that there is a lift 
    \begin{equation*}
        \left(\mathcal{E},\rho:G_{F,S}\to \mathcal{E}^{\times},D:\mathcal{E}\to \widetilde{\mathbf{T}}_{m+n}^S\left(R\Gamma(X_{\widetilde{K}}^{\widetilde{G}_{m+n}},\mathcal{V}_{\widetilde{\lambda}}^{\vee})\right)_{\widetilde{\mathfrak{m}}^{\vee}}\right)
    \end{equation*} of $D_{\widetilde{\mathfrak{m}}^{\vee}}$ to a Cayley--Hamilton representation with $\mathcal{E}/(\widetilde{\mathfrak{m}}^{\vee})^i\mathcal{E}$ being torsion semi-stable with weights in $[-a,a]$ for every $i\geq 1$.

    We can now set $D_{\widetilde{\mathfrak{m}}}:=(\overline{\iota}\circ D_{\widetilde{\mathfrak{m}}^{\vee}})^{\vee}\varepsilon_p^{1-2(m+n)}$. It clearly satisfies $D_{\widetilde{\mathfrak{m}}}(X-\textnormal{Frob}_w)=\widetilde{P}_{m+n,w}(X)$. To see that the induced action of $R_{\overline{D}_{\widetilde{\mathfrak{m}}}}$ factors through the quotient $R_{\overline{D}_{\widetilde{\mathfrak{m}}}}^{\{\Bar{v}\}\textnormal{-st},[1-2(m+n)-a,a+2(m+n)-1]}$, we note that \begin{equation*}
        \bigg(\mathcal{E}^{\textnormal{op}},\rho^{\vee}\varepsilon_p^{1-2(m+n)}:G_{F,S}\to (\mathcal{E}^{\textnormal{op}})^{\times},
    \end{equation*}
    \begin{equation*}
        D^{\vee}(1-2(m+n)):\mathcal{E}^{\textnormal{op}}\cong \mathcal{E}\xrightarrow{\iota\circ D} \widetilde{\mathbf{T}}_{m+n}^S\left(R\Gamma_c(X_{\widetilde{K}}^{\widetilde{G}_{m+n}},\mathcal{V}_{\widetilde{\lambda}})\right)_{\widetilde{\mathfrak{m}}}\bigg)
    \end{equation*}
    is a lift of $D_{\widetilde{\mathfrak{m}}}$ to a Cayley--Hamilton representation. As $\mathcal{E}^{\textnormal{op}}/\widetilde{\mathfrak{m}}^i\mathcal{E}^{\textnormal{op}}$ acts faithfully on the Pontryagin dual $(\mathcal{E}/\widetilde{\mathfrak{m}}^i\mathcal{E})^{\vee}$, and being torsion semi-stable with weights in $[1-2(m+n)-a,a+2(m+n)+1]$ is stable under Pontryagin duality, and passing to sub-representations, we see that $(\mathcal{E}^{\textnormal{op}},\rho^{\vee},D^{\vee})$ is torsion semi-stable with weights in $[1-2(m+n)-a,a+2(m+n)+1]$.
    \end{proof}

    \begin{Rem}
        In the $\wt{\mf{m}}$ decomposed generic case of Proposition \ref{Prop: LGC for Gtilde finite level} it is also true that $R_{\ol{D}_{\wt{\mf{m}},(c)}}$ factors through $R_{\overline{D}_{\widetilde{\mathfrak{m}},(c)}}^{\textnormal{st},\widetilde{\lambda}_{\overline{v}}}$, but we make the statement for $R_{\overline{D}_{\widetilde{\mathfrak{m}}}}^{\{\Bar{v}\}\textnormal{-st},[-a,a]}$ with an eye towards our integral local-global compatibility results for $\GL_n/F$.
    \end{Rem}

\subsection{Proof of Theorem \ref{main theorem: LGC at p for automorphic Galois repns}}
    We argue one place at a time. Fix a place $v|p$ of $F$ and let $\Bar{v}$ denote the place of $F^+$ underneath. The goal is to apply Proposition \ref{Prop: LGC for Gtilde finite level} with $T=S_p(F^+)\setminus \{\Bar{v}\}$ and the maximal ideal $\mathfrak{m}\leq \mathbf{T}^S$ containing $\ker \left(\mathbf{T}^S\to \textnormal{End}(\iota^{-1}\pi^{\infty})\right)$.
    
    By cyclic base change (\cite{Art89}), we can assume that the following hold.
    \begin{itemize}
        \item The CM field $F$ satisfies Assumption \ref{ass_CMfieldassumption}.
        \item We have $2[F^+_{\Bar{v}}:\mathbf{Q}_p]<[F^+:\mathbf{Q}]$.
        \item The smooth $\mathbf{C}$-representation $\pi_{\Bar{v}}$ of $\textnormal{GL}_n(F_v)\times \textnormal{GL}_n(F_{v^c})$ is $\textnormal{Iw}_{\Bar{v}}$-spherical.
    \end{itemize} 

    Fix an integer $m\geq n$ large enough so that Theorem \ref{Th: key theorem on middle degree coh} applies with our choice of $n\geq 2$, $F$ and $T=S_p(F^+)\setminus \{\Bar{v}\}$. Let $\widetilde{\Pi}$ be a $\xi$-cohomological cuspidal automorphic representation of $\widetilde{G}_{m}(\mathbf{A}_{F^+})$ admitting an Iwahori-fixed vector at $\Bar{v}$ supplied by Lemma \ref{Lem: auxiliary non-Eis dec gen form}. Let $S$ be a finite set of finite places of $F^+$ containing the $p$-adic places as in Assumption \ref{assn_setofbadprimes}, such that both $\pi$ and $\widetilde{\Pi}$ are unramified outside of $S$. Write $\mathfrak{m}\leq \mathbf{T}^S$, and $\widetilde{\mathfrak{n}}\leq \widetilde{\mathbf{T}}^S_m$, for the maximal ideals containing $\ker(\mathbf{T}^S\to \textnormal{End}(\pi^{\infty}))$ and $\ker (\widetilde{\mathbf{T}}^S\to \textnormal{End}(\widetilde{\Pi}^{\infty}))$, respectively. Define the automorphic maximal ideal $\widetilde{\mathfrak{m}}=\mathcal{S}_m^{\ast}(\mathfrak{m},\widetilde{\mathfrak{n}})\leq \widetilde{\mathbf{T}}_{m+n}^S$ and note that it satisfies (iv) of Proposition \ref{Prop: LGC for Gtilde finite level} by construction.

    We set $\widetilde{K}\leq \widetilde{G}_{m+n}(\mathbf{A}_{F^+}^{\infty})$ to be an $S$-good subgroup satisfying the following (see the proof of \cite[Lemma 3.2.1]{ACC23} for a construction).
    \begin{itemize}
        \item It is decomposed with respect to $P_m$: we have 
        \begin{equation*}
            K_{M_m}:= \im\left(\widetilde{K}\cap P_m(\mathbf{A}_{F^+}^{\infty})\to M_m(\mathbf{A}_{F^+}^{\infty})\right) = \widetilde{K}\cap M_m(\mathbf{A}_{F^+}^{\infty}).
        \end{equation*}
        \item We have $\widetilde{K}_{\Bar{v}}= \widetilde{\textnormal{Iw}}_{\Bar{v}}$.
        \item The open subgroup $K_{M_m}=\widetilde{K}\cap M_m(\mathbf{A}_{F^+}^{\infty})$ is of the form $K\times \widetilde{L}\leq G(\mathbf{A}_{F^+}^{\infty})\times \widetilde{G}_m(\mathbf{A}_{F^+}^{\infty})$ such that $\pi$ is $K$-spherical and $\widetilde{\Pi}$ is $\widetilde{L}$-spherical.
    \end{itemize}

    Let $E/\mathbf{Q}_p$ be a finite field extension satisfying $| \Hom(F,E)| =[F:\mathbf{Q}]$. By Theorem \ref{Th: Delta torsion vanishing} and the fact that $m\geq n$, for any weight $\widetilde{\lambda}\in (\mathbf{Z}^{2(m+n)}_+)^{\Hom (F^+,E)}$, we have $\widetilde{\mathbf{T}}_{m+n}^S$-equivariant isomorphism
    \begin{equation*}
        H^{d_m+\lfloor\frac{d_n}{2}\rfloor+1}_c(X^{\widetilde{G}_{m+n}}_{\widetilde{K}},\mathcal{V}_{\widetilde{\lambda}})_{\widetilde{\mathfrak{m}}}[1/p,1/\Delta_q]\xrightarrow{\sim}  H^{d_m+\lfloor\frac{d_n}{2}\rfloor}_{\partial}(X^{\widetilde{G}_{m+n}}_{\widetilde{K}},\mathcal{V}_{\widetilde{\lambda}})_{\widetilde{\mathfrak{m}}}[1/p,1/\Delta_q]
    \end{equation*}
    and the latter admits $H^{d_m+\lfloor\frac{d_n}{2}\rfloor}_!(\partial X^{P_{m}}_{\widetilde{K}},\mathcal{V}_{\widetilde{\lambda}})_{\widetilde{\mathfrak{m}}}[1/p,1/\Delta_q]$ as a Hecke equivariant subquotient
    where $H_!^{i}=\im(H_c^i\to H^i)$ denotes interior cohomology.
    In particular, applying Proposition \ref{Prop: LGC for Gtilde finite level}, we obtain the following.
    \begin{itemize}
        \item Given any $\widetilde{\lambda}\in (\mathbf{Z}_+^{2(m+n)})^{\widetilde{I}_p}$, there is a continuous determinant
    \begin{equation*}
        D_{\widetilde{\mathfrak{m}}}:G_{F,S}\to \widetilde{\mathbf{T}}^S_{m+n}\left(H^{d_m+\lfloor\frac{d_n}{2}\rfloor}_!( \partial X_{\widetilde{K}}^{P_m},\mathcal{V}_{\widetilde{\lambda}})_{\widetilde{\mathfrak{m}}}\right)[1/p,1/\Delta_q]
    \end{equation*}
    with $D_{\widetilde{\mathfrak{m}}}(X-\textnormal{Frob}_w)=\widetilde{P}_{m+n,w}(X)$ for $w$ not lying above $S$ and such that the induced action of $R_{\overline{D}_{\widetilde{\mathfrak{m}}}}$ on $H^{d_m+\lfloor\frac{d_n}{2}\rfloor}_!( \partial X_{\widetilde{K}}^{P_m},\mathcal{V}_{\widetilde{\lambda}})_{\widetilde{\mathfrak{m}}}[1/\Delta_q,1/p]$ is supported on $R_{\overline{D}_{\widetilde{\mathfrak{m}}}}^{\textnormal{st},\widetilde{\lambda}_{\overline{v}}}$.
    \end{itemize}
    
    We claim that the theorem follows. To see this, write $\widetilde{\mu}\in (\mathbf{Z}_+^{2m})^{\Hom(F^+,E)}=(\mathbf{Z}_+^{2m})^{\widetilde{I}_p}$ such that $(\widetilde{\mu}_{\iota^{-1}\tau})_{\tau:F^+\hookrightarrow \mathbf{C}}$ is the highest weight of $\xi$. Twisting $\pi$ by a power of the determinant character, we can assume that, for every $\tau\in \widetilde{I}_p$,
    \begin{equation*}
        \widetilde{\lambda}_{\tau}:=(-\lambda_{\iota \tau c,n},...,-\lambda_{\iota \tau c, 1},\widetilde{\mu}_{\tau,1},...,\widetilde{\mu}_{\tau,2m},\lambda_{\iota\tau ,1},...,\lambda_{\iota\tau,n})
    \end{equation*}
    is dominant, that is, it lies in $\mathbf{Z}^{2(m+n)}_+\subset \mathbf{Z}^{2(m+n)}$. Set $\widetilde{\lambda}=(\widetilde{\lambda}_{\tau})_{\tau\in \widetilde{I}_p}$ and note that it is matched with $(\lambda,\widetilde{\mu})$.

    By \cite{Sh74}, twisting $\pi$ by a Hecke character, we can further assume that, for a rational prime $q$ outside $S$ that splits completely in $F$, $\Delta_q$ acts via a non-zero scalar on $\textnormal{Ind}_{P_m(\mathbf{A}_{F^+}^{\infty})}^{\widetilde{G}_{m+n}(\mathbf{A}_{F^+}^{\infty})}\iota^{-1}\pi^{\infty}\otimes \iota^{-1}\widetilde{\Pi}^{\infty}$.

    By \cite[\S~1.1, p.~781]{Harder1991} and Kostant's formula, we have an isomorphism
\begin{equation*}
    \varinjlim_{\widetilde{K}\leq \widetilde{G}_{m+n}(\mathbf{A}_{F^+}^{\infty})}H^{j}_{(c)}(\partial X^{P_{m}}_{\widetilde{K}},\mathcal{V}_{\widetilde{\lambda}})[1/p]=
\end{equation*}
\begin{equation*}
    \bigoplus_{w\in W^{P_m}}\textnormal{Ind}_{P_m(\mathbf{A}_{F^+}^{\infty})}^{\widetilde{G}_{m+n}(\mathbf{A}_{F^+}^{\infty})}\left(\varinjlim_{\widetilde{K}_{M_m}}H^{j-\ell(w)}_{(c)}\left(X_{\widetilde{K}_{M_m}}^{M_m},V_{w\cdot \widetilde{\lambda}}\right)\right)
\end{equation*}
of smooth $E$-representations of $\widetilde{G}_{m+n}(\mathbf{A}_{F^+}^{\infty})$. In particular, by \cite[Theorem 18]{Fr98} (noting that $q_0 = [F^+:\Q]\frac{n(n-1)}{2} < \lfloor \frac{d_n}{2}\rfloor < [F^+:\Q]\frac{n(n+1)}{2} = q_0 + l_0$), and the fact that $(\lambda,\widetilde{\mu})$ is matched with $ \widetilde{\lambda}$, we obtain that the $\overline{\mathbf{Q}}_p$-point $x:\widetilde{\mathbf{T}}^S_{m+n}\to \overline{\mathbf{Q}}_p$ associated with $\left(\textnormal{Ind}_{P_m(\mathbf{A}_{F^+}^{\infty})}^{\widetilde{G}_{m+n}(\mathbf{A}_{F^+}^{\infty})}\iota^{-1}\pi^{\infty}\otimes \iota^{-1}\widetilde{\Pi}^{\infty}\right)^{\widetilde{K}}$
occurs in the $\widetilde{\mathbf{T}}^{S}_{m+n}$-module
\begin{equation*}
    H^{d_m+\lfloor\frac{d_n}{2}\rfloor}_!(\partial X_{\widetilde{K}}^{P_m},\mathcal{V}_{\widetilde{\lambda}})[1/p].
\end{equation*}
Indeed, this is because the kernel of
\begin{equation*}
    H^{d_m+\lfloor\frac{d_n}{2}\rfloor}_c(\partial X_{\widetilde{K}}^{P_m},\mathcal{V}_{\widetilde{\lambda}})[1/p]\to H^{d_m+\lfloor\frac{d_n}{2}\rfloor}_!(\partial X_{\widetilde{K}}^{P_m},\mathcal{V}_{\widetilde{\lambda}})[1/p]
\end{equation*} can be described in terms of the cohomology of boundary strata corresponding to proper parabolic subgroups $Q\leq P_m$ with occurring Hecke eigensystems given by Eisenstein series for $Q$ and, in particular, our Hecke eigensystem cannot occur by strong multiplicity one for isobaric representations \cite[Theorem 4.4]{JacquetShalika1981II}.

Moreover, $x(\Delta_q)\neq 0$ and $\ker(x)\leq \widetilde{\mathfrak{m}}$ by construction. Therefore, we obtain that
\begin{equation*}
    \left(r_{\pi,\iota}\oplus r_{\Pi,\iota}(-n)\oplus r_{\pi,\iota}^{\vee,c}\left(1-2(m+n)\right)\right) |_{G_{F_v}}
\end{equation*}
is semi-stable with $\tau$-labelled Hodge--Tate weights 
\begin{equation*}
    -\lambda_{\iota\tau c,n}+2(n+m)-1>...>\lambda_{\iota\tau,n}.
\end{equation*}
Moreover, by local-global compatibility for cuspidal cohomological automorphic representations of $\widetilde{G}_m$ (cf. \cite[Theorem 2.3.3]{ACC23}) we have
\begin{equation*}
    \textnormal{HT}(r_{\Pi,\iota} |_{G_{F_v}})=\{\widetilde{\mu}_{\tau,1}+2m-1,...,\widetilde{\mu}_{\tau,2m}\}_{\tau\in\widetilde{I}_{\Bar{v}}}.
\end{equation*}
As a consequence, an easy twisting argument shows that $r_{\pi,\iota} |_{G_{F_v}}$ must have the correct Hodge--Tate weights.
    
\qed

\subsection{Automorphic determinants without a nilpotent ideal}
In our final section, we show how our method yields automorphic determinants without nilpotent ideals satisfying local-global compatibility at $p$.

For the following lemma, recall that a good subgroup $\widetilde{K}\leq \widetilde{G}_{m+n}(\mathbf{A}_{F^+}^{\infty})$ is called decomposed with respect to $P_m$ (see e.g. after \cite[Lemma 2.1.7]{ACC23}) if 
\begin{equation*}
    \textnormal{im}(\widetilde{K}\cap P_m\left(\mathbf{A}_{F^+}^{\infty})\to M_m(\mathbf{A}_{F^+}^{\infty})\right)=\widetilde{K}\cap M_m(\mathbf{A}_{F^+}^{\infty}).
\end{equation*}
Moreover, let us extend our notation by writing $P_0\leq \widetilde{G}_n$ for the Siegel parabolic with Levi quotient $G$ and $\mathcal{S}_0:\widetilde{\mathbf{T}}^S_n\to \mathbf{T}^S$ for the unnormalised Satake transform.

\begin{Lemma}\label{Lem: descent of Satake transform}
    Let $n\geq 2$ and $m=0$ or $m\geq n$. Let $\widetilde{K}\leq \widetilde{G}_{m+n}(\mathbf{A}_{F^+}^{\infty})$ be an $S$-good subgroup, and set $K_{M_m}=\widetilde{K}\cap M_m(\mathbf{A}_{F^+}^{\infty})$. Let $\widetilde{\mathfrak{m}}\leq \widetilde{\mathbf{T}}^S_{m+n}$ be a maximal ideal. Let $\widetilde{\lambda}\in (\mathbf{Z}_+^{2(m+n)})^{\widetilde{I}_p}$ and set $(\lambda,\widetilde{\mu})\in (\mathbf{Z}_+^n)^{\widetilde{I}_p\sqcup \widetilde{I}_p^c}\times (\mathbf{Z}_+^{2m})^{\widetilde{I}_p}$ to be the weight associated with it.  Assume that the following hold.
    \begin{itemize}
        \item The set $S$ satisfies Assumption \ref{assn_setofbadprimes}.
        \item The subgroup $\widetilde{K}$ is decomposed with respect to $P_m$ and $\widetilde{K}\cap U_m(F^+\otimes_{\mathbf{Q}}\mathbf{Q}_p)=U_m(\mathcal{O}_{F^+}\otimes_{\mathbf{Z}}\mathbf{Z}_p)$.
        \item In the case of $m\geq n$, we have $K_{M_m}=K\times \widetilde{L}\leq G(\mathbf{A}_{F^+}^{\infty})\times\widetilde{G}_m(\mathbf{A}_{F^+}^{\infty})$.
        \item The maximal ideal $\widetilde{\mathfrak{m}}$ is decomposed generic and it is of the form $\widetilde{\mathfrak{m}}=\mathcal{S}^{\ast}_0(\mathfrak{m})$ or $\widetilde{\mathfrak{m}}=\mathcal{S}^{\ast}_m(\mathfrak{m},\widetilde{\mathfrak{n}})$, respectively, where $\mathfrak{m}\leq \mathbf{T}^S$ and $\widetilde{\mathfrak{n}}\leq \widetilde{\mathbf{T}}_m^S$ are automorphic of levels $K$ and $\widetilde{L}$, and weights $\lambda$ and $\widetilde{\mu}$, respectively, and are non-Eisenstein.
        \item The chosen lattices $\mathcal{V}_{\widetilde{\lambda}}^W\subset V_{\widetilde{\lambda}},\mathcal{V}_{\lambda}^W\subset V_{\lambda}$, and $\mathcal{V}_{\widetilde{\mu}}^W\subset V_{\widetilde{\mu}}$ are the integral dual Weyl modules introduced in, for instance, \cite[\S2.2.1]{ACC23}.
    \end{itemize}

    Then the unnormalised Satake transform $\mathcal{S}_m:\widetilde{\mathbf{T}}^S_{m+n}\to \mathbf{T}_{M_m}^S$ descends to an algebra homomorphism
    \begin{equation}\label{Eq: Satake transform descent}
        \overline{\mathcal{S}}_m: \widetilde{\mathbf{T}}^S_{m+n}\left(R\Gamma_c(X_{\widetilde{K}}^{\widetilde{G}_{m+n}},\mathcal{V}_{\widetilde{\lambda}}^W)_{\widetilde{\mathfrak{m}}}\right)\to \mathbf{T}^S_{M_m}\left(R\Gamma(X_{K_{M_m}}^{M_m},\mathcal{V}_{\lambda}^W\otimes\mathcal{V}_{\widetilde{\mu}}^W)_{(\mathfrak{m},\widetilde{\mathfrak{n}})}\right).
    \end{equation}
\end{Lemma}
\begin{proof}
    Note that, by Theorem \ref{th_CSvanishing} and the argument of \cite[Theorem 2.4.2]{ACC23} (using that $\mathfrak{m}$ and, in the case of $m\geq n$, $\widetilde{\mathfrak{n}}$ are non-Eisenstein), we have a $\widetilde{\mathbf{T}}^S_{m+n}$-equivariant isomorphism
\begin{equation}\label{Eq: excision iso}
    \tau_{\leq d_{m+n}-2}\left(R\Gamma(\partial X_{\widetilde{K}}^{P_{m}},\mathcal{V}_{\widetilde{\lambda}}^W)_{\widetilde{\mathfrak{m}}}\right)[-1] \xrightarrow{\sim}\tau_{\leq d_{m+n}-1}R\Gamma_c(X_{\widetilde{K}}^{\widetilde{G}_{m+n}},\mathcal{V}_{\widetilde{\lambda}}^W)_{\widetilde{\mathfrak{m}}}.
\end{equation}

Moreover, $R\Gamma(\partial X_{\widetilde{K}}^{P_{m}},\mathcal{V}_{\widetilde{\lambda}}^W)_{\widetilde{\mathfrak{m}}}$ admits
\begin{equation}\label{Eq: Levi direct summand}
\mathcal{S}_m^{\ast}R\Gamma(X_{K_{M_m}}^{M_m},\mathcal{V}_{\lambda}^W\otimes\mathcal{V}_{\widetilde{\mu}}^W)_{(\mathfrak{m},\widetilde{\mathfrak{n}})}
\end{equation}
as a $\widetilde{\mathbf{T}}^S_{m+n}$-equivariant direct summand. Indeed, arguing as in the proof of \cite[Theorem 4.2.1]{ACC23}, this reduces to the sub-claim that $R\Gamma_{\textnormal{cont}}(U_m(\mathcal{O}_{F^+}\otimes_{\mathbf{Z}}\mathbf{Z}_p),\mathcal{V}_{\widetilde{\lambda}}^W)$ admits $\mathcal{V}_{\lambda}^W\otimes\mathcal{V}_{\widetilde{\mu}}^W[0]$ as a direct summand in $D^+(\mathcal{O}[K_{M_m}])$. By the proof of \cite[Lemma 3.6]{Hev26}, there are maps
\begin{equation*}
    \Gamma(U_m(\mathcal{O}_{F^+}\otimes_{\mathbf{Z}}\mathbf{Z}_p),\mathcal{V}_{\widetilde{\lambda}}^W)[0]\to R\Gamma_{\textnormal{cont}}(U_m(\mathcal{O}_{F^+}\otimes_{\mathbf{Z}}\mathbf{Z}_p),\mathcal{V}_{\widetilde{\lambda}}^W)\to \mathcal{V}_{\widetilde{\lambda}}^W[0]
\end{equation*}
 with the composite being the canonical inclusion and so the claim follows from \cite[Proposition 2.10]{NT16}. 

On the other hand, the top cohomological degree for \eqref{Eq: Levi direct summand} is at most $d_m+d_n-1$. If $m\geq n$, this is bounded by $d_{m+n}-2$ and so
\begin{equation*}
    \tau_{\leq d_{m+n}-2}\mathcal{S}_m^{\ast}R\Gamma(X_{K_{M_m}}^{M_m},\mathcal{V}_{\lambda}^W\otimes\mathcal{V}_{\widetilde{\mu}}^W)_{(\mathfrak{m},\widetilde{\mathfrak{n}})}\xrightarrow{\sim } \mathcal{S}_m^{\ast}R\Gamma(X_{K_{M_m}}^{M_m},\mathcal{V}_{\lambda}^W\otimes\mathcal{V}_{\widetilde{\mu}}^W)_{(\mathfrak{m},\widetilde{\mathfrak{n}})}.
\end{equation*}
In particular, \eqref{Eq: Levi direct summand} becomes a direct summand of $\tau_{\leq d_{m+n}-2}\left(R\Gamma(\partial X_{\widetilde{K}}^{P_{m}},\mathcal{V}_{\widetilde{\lambda}}^W)_{\widetilde{\mathfrak{m}}}\right)$. The lemma then follows by \eqref{Eq: excision iso}.

If $m=0$, note that degree $0$ cohomology of $X_{K_{M_m}}^{M_m}$ vanishes after localisation at a non-Eisenstein maximal ideal $\mathfrak{m}$. By Poincar\'e duality with torsion coefficients, its top degree cohomology localised at $\mathfrak{m}$ vanishes as well. In particular, the argument of the previous paragraph applies.
\end{proof}

The following theorem is on the existence of automorphic determinants without a nilpotent ideal. Note that this result can already be obtained by using the group $\widetilde{G}_n$ and so it is independent of the new idea of this article.

\begin{Th}\label{Th: existence of automorphic det for G}
    Consider an $S$-good subgroup $K\leq G(\mathbf{A}_{F^+}^{\infty})$, a maximal ideal $\mathfrak{m}\leq \mathbf{T}^S$, and a weight $\lambda\in (\mathbf{Z}_+^n)^{\Hom(F,E)}$. Assume that the following conditions hold.
    \begin{enumerate}
        \item The CM field $F$ satisfies Assumption \ref{ass_CMfieldassumption}.
        \item The set $S$ satisfies Assumption \ref{assn_setofbadprimes}.
        \item The maximal ideal $\mathfrak{m}$ is automorphic of level $K$ and weight $\lambda$ and is non-Eisenstein and decomposed generic.
        \item The lattice $\mathcal{V}_{\lambda}^{W}\subset V_{\lambda}$ is the integral dual Weyl module as in \cite[\S2.2.1]{ACC23}.
    \end{enumerate}
    There exists a continuous $n$-dimensional group determinant
    \begin{equation*}
        D_{\mathfrak{m}}:G_{F,S}\to \mathbf{T}^S\left(R\Gamma(X_K^G,\mathcal{V}_{\lambda}^{W})\right)_{\mathfrak{m}}
    \end{equation*}
     such that, for every finite place $w$ of $F$ not lying above $S$, we have $D_{\mathfrak{m}}(X-\textnormal{Frob}_w)=P_w(X)$.
\end{Th}
\begin{proof}
    Twisting $\mathfrak{m}$ by a suitable Hecke character, we can assume that $\widetilde{\mathfrak{m}}:=\mathcal{S}_0^{\ast}(\mathfrak{m})\leq \widetilde{\mathbf{T}}^S_n$ is decomposed generic and $\lambda$ matches a dominant weight $\widetilde{\lambda}$ for $\widetilde{G}_0$. Therefore, by Theorem \ref{Th: Existence of group determinant for unitary group}, Poincar\'e duality and Lemma \ref{Lem: descent of Satake transform} applied with $m=0$, we have the following.
    \begin{itemize}
        \item For any continuous character $\chi: G_{F,S}\to \mathcal{O}^{\times}$ of finite odd order, prime-to-$p$, there exists a continuous $2n$-dimensional determinant
        \begin{equation*}
            \widetilde{D}_{\mathfrak{m},\chi}:G_{F,S}\to \mathbf{T}^S(R\Gamma(X_K^G,\mathcal{V}_{\lambda}^W)_{\mathfrak{m}})
        \end{equation*}
        such that, for every place $w$ of $F$, not lying above $S$, we have
        \begin{equation*}
            \widetilde{D}_{\mathfrak{m},\chi}(X-\textnormal{Frob}_w)=
        \end{equation*}
        \begin{equation*}
            \chi(\textnormal{Frob}_w)^nP_w(\chi(\textnormal{Frob}_w)^{-1}X)\chi(\textnormal{Frob}_{w^c})^{-n}q_w^{n(2n-1)}P_{w^c}^{\vee}(q_w^{1-2n}\chi(\textnormal{Frob}_{w^c})X).
        \end{equation*}
    \end{itemize}
    Indeed, for $\chi=1$ this is immediate, and, for general $\chi$, it follows from the $\chi=1$ case by the second half of the proof of \cite[Proposition 5.8]{NT16}.

    Using this as an input, the 'separation by parts' argument of \cite[\textsection V.3]{Sch15} finishes the proof.
\end{proof}

\begin{Th}\label{Th: LGC without nilp ideal}
    Consider an $S$-good subgroup $K\leq G(\mathbf{A}_{F^+}^{\infty})$, a maximal ideal $\mathfrak{m}\leq \mathbf{T}^S$ that is automorphic of level $K$ and a weight $\lambda\in (\mathbf{Z}_+^n)^{\Hom(F,E)}$. Assume that the following properties are satisfied.
    \begin{enumerate}
        \item The CM field $F$ satisfies Assumption \ref{ass_CMfieldassumption}.
        \item The set $S$ satisfies Assumption \ref{assn_setofbadprimes}.
        \item We have $K_p=\textnormal{Iw}_p$.
        \item The maximal ideal $\mathfrak{m}$ is non-Eisenstein and decomposed generic.
        \item For every $p$-adic place $\Bar{v}$ of $F^+$, we have $2[F^+_{\Bar{v}}:\mathbf{Q}_p]<[F^+:\mathbf{Q}]$.
        \item The lattice $\mathcal{V}_{\lambda}^{W}\subset V_{\lambda}$ is the integral dual Weyl module as in \cite[\S2.2.1]{ACC23}.
    \end{enumerate}
    There exists a continuous $n$-dimensional group determinant
    \begin{equation*}
        D_{\mathfrak{m}}:G_{F,S}\to \mathbf{T}^S\left(R\Gamma(X_K^G,\mathcal{V}_{\lambda}^{W})\right)_{\mathfrak{m}}
    \end{equation*}
     and the induced action of $R_{\overline{D}_{\mathfrak{m}}}$ factors through $R_{\overline{D}_{\mathfrak{m}}}^{\textnormal{st},[a,b]}$ for some integers $a\leq b$.
\end{Th}
\begin{proof}
    We argue one place at a time. Fix a $p$-adic place $\Bar{v}$ of $F^+$ and write $v\in\widetilde{S}_{p}$ for the place lying above $\Bar{v}$. Fix an integer $m\geq n$ large enough for Theorem \ref{Th: key theorem on middle degree coh} to apply with the choice of $n\geq2$, $F$ and $T=S_p(F^+)\setminus \{\Bar{v}\}$.

    Choose a field isomorphism $\iota:\overline{\mathbf{Q}}_p\xrightarrow{\sim}\mathbf{C}$, and a $\xi$-cohomological cuspidal automorphic representation $\widetilde{\Pi}$ of $\widetilde{G}_m(\mathbf{A}_{F^+})$ such that the following hold true.
    \begin{itemize}
        \item The representation $\widetilde{\Pi}_{p}$ is $\widetilde{\textnormal{Iw}}_{p}$-spherical.
        \item The maximal ideal $\widetilde{\mathfrak{n}}\leq \widetilde{\mathbf{T}}^S_m$ above $\ker(\widetilde{\mathbf{T}}^S_m\to \textnormal{End}(\widetilde{\Pi}))$ is non-Eisenstein and decomposed generic.
    \end{itemize}
    We write $\widetilde{\mu}\in (\mathbf{Z}_+^{2m})^{\widetilde{I}_p}$ for the highest weight associated with $\xi$ and $\iota$. By possibly enlarging $S$, still satisfying Assumption \ref{assn_setofbadprimes}, we can assume that $\widetilde{\Pi}$ is unramified outside of $S$. To see that this is harmless, write $S'$ for the enlarged set and note that one can separately take care of local-global compatibility at $S'\setminus S$ by choosing $\widetilde{\Pi}'$ unramified at this set and applying Theorem \ref{Th: existence of automorphic det for G}.

    By twisting $\mathfrak{m}$ by a suitable character, we can assume that the following hold.
    \begin{itemize}
        \item The maximal ideal $\widetilde{\mathfrak{m}}=\mathcal{S}^{\ast}_m(\mathfrak{m},\widetilde{\mathfrak{n}})$ is decomposed generic.
        \item The (absolutely irreducible) Galois representations $\Bar{\rho}_{\mathfrak{m}}$, $\overline{\rho}_{\widetilde{\mathfrak{n}}}\varepsilon_p^{-n}$ and $ \Bar{\rho}_{\mathfrak{m}}^{\vee,c}\varepsilon^{1-2(m+n)}_p$ are pairwise non-isomorphic.
        \item The weight $\widetilde{\lambda}$ matched with $(\lambda,\widetilde{\mu})$ is dominant.
    \end{itemize}

    We choose an $S$-good subgroup $\widetilde{K}\leq \widetilde{G}_{m+n}(\mathbf{A}_{F^{+}}^{\infty})$ satisfying the following:
    \begin{itemize}
        \item It is decomposed with respect to $P_m$.
        \item We have $\widetilde{K}_{p}=\widetilde{\textnormal{Iw}}_{p}$.
        \item We have $K_{M_m}:=\widetilde{K}\cap M_m(\mathbf{A}_{F^+}^{\infty})=K\times \widetilde{L}$ with $\widetilde{L}\leq \widetilde{G}_m(\mathbf{A}_{F^+}^{\infty})$ such that $\widetilde{\Pi}^{\infty}$ admits $\widetilde{L}$-fixed vectors.
    \end{itemize}
    An application of Proposition \ref{Prop: LGC for Gtilde finite level} yields a $2(m+n)$-dimensional determinant
    \begin{equation*}
        D_{\widetilde{\mathfrak{m}}}:G_{F,S}\to \widetilde{A}:=\widetilde{\mathbf{T}}^S_{m+n}(R\Gamma_c(X_{\widetilde{K}}^{\widetilde{G}_{m+n}},\mathcal{V}_{\widetilde{\lambda}}^{W})_{\widetilde{\mathfrak{m}}}),
    \end{equation*}
    with the induced action of $R_{\overline{D}_{\widetilde{\mathfrak{m}}}}$ factoring through $R_{\overline{D}_{\widetilde{\mathfrak{m}}}}^{\{\Bar{v}\}\textnormal{-st},[-a,a]}$ for some $a\geq 1$,
where $\mathcal{V}_{\widetilde{\lambda}}^{W}\subset V_{\widetilde{\lambda}}$ denotes the integral dual Weyl module as in \cite[\S2.2.1]{ACC23}.

By Lemma \ref{Lem: descent of Satake transform}, the Satake transform descends to
\begin{equation*}
    \overline{\mathcal{S}}_m:\widetilde{A}\to A:=\mathbf{T}^S_{M_m}\left(R\Gamma(X_{K_{M_m}}^{M_m},\mathcal{V}_{\lambda}^W\otimes\mathcal{V}_{\widetilde{\mu}}^W)_{(\mathfrak{m},\widetilde{\mathfrak{n}})}\right). 
\end{equation*}
By Lemma \ref{Lem: effect of Satake transform}, Theorem \ref{Th: Existence of group determinant for unitary group} and Theorem \ref{Th: existence of automorphic det for G}, for $k\geq 1$, we have
\begin{equation}\label{Eq: reducibility of determinant}
    D_k:=D_{\widetilde{\mathfrak{m}}}\otimes_{\widetilde{A},\overline{\mathcal{S}}_m}A/(\mathfrak{m},\widetilde{\mathfrak{n}})^kA=D_{\mathfrak{m}}\oplus D_{\widetilde{\mathfrak{n}}}(-n)\oplus D_{\mathfrak{m}}^{\vee,c}\left(1-2(m+n)\right).
\end{equation}
In particular, $D_k$ admits a lift to a torsion semi-stable Cayley--Hamilton representation $(\mathcal{E}_k,\rho_k,D^{\textnormal{st}}_k)$ and we can assume that $A/(\mathfrak{m},\widetilde{\mathfrak{n}})^kA[G_{F,S}]\xrightarrow{\rho_k}\mathcal{E}_k$ is surjective as the category of torsion semi-stable Galois representations with weights in $[-a,a]$ is closed under taking sub-objects. In particular, by \cite[Lemma 1.18 (i)]{Che14}, we have an $A[G_{F,S}]$-linear surjection
\begin{equation*}
    \mathcal{E}_k\twoheadrightarrow A/(\mathfrak{m},\widetilde{\mathfrak{n}})^kA[G_{F,S}]/\ker(D_{k}).
\end{equation*}
Moreover, since $D_k$ is residually multiplicity-free, we have $\ker(D_k)\leq \ker(D_{\mathfrak{m}})$ by \cite[Lemma 3.2.4 (2)]{ACC23}, and we obtain an $A[G_{F,S}]$-linear surjection
\begin{equation*}
    \mathcal{E}_k\twoheadrightarrow A/(\mathfrak{m},\widetilde{\mathfrak{n}})^kA[G_{F,S}]/\ker(D_k)\twoheadrightarrow A/(\mathfrak{m},\widetilde{\mathfrak{n}})^kA[G_{F,S}]/\ker(D_{\mathfrak{m}})\cong M_n(A/(\mathfrak{m},\widetilde{\mathfrak{n}})^kA),
\end{equation*}
where, for the last identification, we used that $\mathfrak{m}$ is non-Eisenstein (cf. \cite[Theorem 2.22]{Che14}).
In particular, using that the category of torsion semi-stable Galois representations with weights in $[-a,a]$ is stable under taking quotients, we see that the Galois representation $\rho_{\mathfrak{m}}:G_{F,S}\to \textnormal{GL}_n(A/(\mathfrak{m},\widetilde{\mathfrak{n}})^kA)$ associated with $D_{\mathfrak{m}}:G_{F,S}\to A/(\mathfrak{m},\widetilde{\mathfrak{n}})^kA$ lies in this category.

To conclude, it suffices to prove that the natural algebra homomorphism
\begin{equation*}
    \mathbf{T}^S(R\Gamma(X_K^G,\mathcal{V}_{\lambda}^W)_{\mathfrak{m}})\to A
\end{equation*}
is injective. This follows from the (derived) K\"unneth formula, the isomorphism
\begin{equation*}
    R\Gamma(X_{\widetilde{L}}^{\widetilde{G}_m},\mathcal{V}_{\widetilde{\mu}}^W)_{\widetilde{\mathfrak{n}}}\cong H^{d_m}(X_{\widetilde{L}}^{\widetilde{G}_m},\mathcal{V}_{\widetilde{\mu}}^W)_{\widetilde{\mathfrak{n}}}[-d_m]
\end{equation*}
in $D^+(\mathcal{O})$ and the fact that $H^{d_m}(X_{\widetilde{L}}^{\widetilde{G}_m},\mathcal{V}_{\widetilde{\mu}}^W)_{\widetilde{\mathfrak{n}}}$ is $p$-torsion-free.
\end{proof}

\medskip
\printbibliography

\end{document}